\documentclass[11pt]{amsart}
\usepackage[T1]{fontenc}
\usepackage{lmodern}
\usepackage{amssymb,mathtools,microtype}
\usepackage{graphicx,tikz}
\usetikzlibrary{arrows.meta,calc}
\usepackage[letterpaper,textwidth=6.2in,textheight=8.6in,centering]{geometry}
\usepackage[hidelinks,bookmarksnumbered,pdfdisplaydoctitle]{hyperref}
\numberwithin{equation}{section}
\theoremstyle{plain}
\newtheorem{theorem}{Theorem}[section]

\newtheorem{proposition}[theorem]{Proposition}
\newtheorem{lemma}[theorem]{Lemma}
\theoremstyle{remark}

\allowdisplaybreaks[2]
\title[Action minimizers for double-double orbits]{Collision-free action minimizers for prograde double-double orbits
in the equal-mass four-body problem}
\author[Z. Meng]{Zijian Meng}
\address{School of Mathematics, Shandong University, Jinan 250100,
Shandong, People's Republic of China}
\email{202311792@mail.sdu.edu.cn}
\date{}
\hypersetup{
  pdftitle={Collision-free action minimizers for double-double orbits in the planar equal-mass four-body problem},
  pdfauthor={Zijian Meng},
  pdfkeywords={four-body problem, double-double orbit, action minimization, collision exclusion}}
\begin{document}

\begin{abstract}
In the planar equal-mass four-body problem, we consider the collinear to rectangle boundary problem introduced by Kuang and Yan~\cite{KY} for prograde double-double orbits.
We prove that for every rotation angle $0<\alpha\leq\pi/4$, the action minimum is attained and every minimizer is collision-free, extending Kuang and Yan's range $0<\alpha\leq\pi/7$.
The proof uses an explicit family of comparison paths
to obtain an upper bound for the action. By constructing
a new path through reflection across the rectangle axis,
a lower bound for the action of paths with collisions
is established using the Kepler action estimates.
Symmetric extension then yields periodic or quasiperiodic double-double orbits according as $\alpha/\pi$ is rational or irrational.
\end{abstract}

\maketitle

\tableofcontents

\section{Introduction}\label{sec:intro}
The double-double orbits were first found numerically by
Vanderbei~\cite{Vanderbei} in 2003 in his study of the planar
equal-mass four-body problem. In such an orbit, the four bodies
form two pairs located on opposite sides of the origin. The two
bodies in each pair revolve around their own center of mass,
while the two centers of mass revolve around the origin.
According to the directions of these two revolutions, the
double-double orbits are divided into two types: retrograde
double-double orbits and prograde double-double orbits.
A double-double orbit is called retrograde if the two
revolutions follow opposite directions, and prograde if they
follow the same direction. Both types of orbits have a common
geometric property: the four bodies form a parallelogram
throughout the motion, and the two bodies in each pair
periodically exchange their positions along the line joining
the two centers of mass.

The mathematical existence of the double-double orbits can
be traced back to the variational studies of
Chen~\cite{Chen01,ChenBin,Chen03}. In the equal-mass parallelogram four-body problem, Chen~\cite{Chen01} applied the variational method to study action-minimizing orbits and used binary decompositions of the action functional to construct symmetric periodic solutions~\cite{ChenBin,Chen03}.
Later, Ferrario and Terracini~\cite{FT} introduced a general variational argument to exclude collisions for equivariant action minimizers in the $N$-body problem. The retrograde double-double orbits can be seen as one of
their many applications. Actually, they showed in ~\cite{FT}(see also ~\cite{Chen03}) that in the parallelogram equal-mass
four-body problem, there exists a set of collision-free action minimizers connecting a collinear configuration
and a rectangular configuration. This set coincides with the set of retrograde double-double orbits.
For double-double orbits, prescribing the order of the four bodies at the endpoints of the fundamental arc which connects a collinear configuration at $t=0$ to a rectangular configuration separates the prograde problem from the retrograde one.
In 2018, Kuang and Yan~\cite{KY} introduced the boundary value problem corresponding to prograde double-double orbits and showed the existence of collision-free action minimizers for a range of rotation angles. They proved that the minimizing path is collision-free and can be extended to a periodic or quasiperiodic orbit for any rotation angle $0<\alpha\leq\pi/7$~\cite[Lemma~1.1 and Theorem~1.2]{KY}. Two conventions for the rotation angle and the time unit are used here. In 2015, Peng, Yan, Xu and Ouyang~\cite{PYXO} studied the stability of the double double orbits with mass family $(1,m,m,1)$, where the rotation angle $\Theta$ is measured between two collinear configurations over a time interval of length $1$. In this paper, we consider the equal-mass case $m=1$ and follow the setting of Kuang and Yan~\cite{KY}: the fundamental arc connects a collinear configuration at $t=0$ to a rectangular configuration with rotation angle $\alpha$ at $t=1$.
At $t=2$, the collinear configuration is obtained from
the initial configuration by a rotation of $\Theta=2\alpha$
and an exchange of the positions of the two bodies
in each binary.

Recently, the author studied the linear stability of
equal-mass double-double orbits via Maslov-type index
theory~\cite{Meng}.
In particular, the results in that paper indicate
linear stability for $\Theta=\pi/3$ and linear
instability for $\Theta=\pi/2$ in the prograde case. However, for these angles the orbits had only been found numerically and their existence had not been rigorously proved. So, these two cases motivate the existence problem considered here and the goal of this paper is to prove that the action minimizer is collision-free and extends to a periodic or quasiperiodic orbit for any rotation angle $0<\alpha\leq\pi/4$, or equivalently $0<\Theta\leq\pi/2$.

We take all four masses and the gravitational constant to be $1$, and identify $\mathbb R^2$ with $\mathbb C$ under the Euclidean dot product $u\cdot v=\operatorname{Re}(u\overline v)$.
Multiplication by $e^{i\beta}$ rotates vectors counterclockwise by $\beta$.
Write $q=(q_1,q_2,q_3,q_4)$ and impose central symmetry about the origin:
\[
 q_4=-q_1,\qquad q_3=-q_2 .
\]
Bodies $1$ and $2$ form one binary with center $c_{12}=(q_1+q_2)/2$, and bodies $4$ and $3$ form the opposite binary with center $c_{43}=-c_{12}$.
The internal binary vector $z$ and the vector $w$ between the two binary centers are
\[
 z=q_1-q_2,\qquad w=c_{12}-c_{43}=q_1+q_2,
\]
from which the individual positions are recovered by
\[
 q_1=\tfrac12(w+z),\qquad q_2=\tfrac12(w-z).
\]
Geometrically, $z$ points from $q_2$ to $q_1$, and $w$ points from $c_{43}$ to $c_{12}$.

Let $\Sigma_\alpha$ be the space of $H^1([0,1],(\mathbb R^2)^4)$ paths $q$ with central symmetry whose endpoints take the form
\begin{equation}\label{ends}
 \begin{aligned}
 q_1(0)&=a_1+a_2, & q_2(0)&=a_1,\\
 q_1(1)&=e^{i\alpha}(b_1+i b_2), &
 q_2(1)&=e^{i\alpha}(b_1-i b_2)
 \end{aligned}
\end{equation}
for some real parameters $a_1,a_2,b_1,b_2\geq 0$.
In terms of $w$ and $z$, the boundary conditions are
\[
 \begin{array}{c|cc}
       & w & z \\ \hline
 t=0   & 2a_1+a_2       & a_2 \\
 t=1   & 2b_1e^{i\alpha} & 2b_2 i e^{i\alpha}.
 \end{array}
\]
At a nondegenerate initial configuration, both $w(0)$ and $z(0)$ point along the positive real axis.
At a nondegenerate terminal rectangle, $w(1)$ points along the rectangle axis $e^{i\alpha}$ and $z(1)$ points along the perpendicular direction $ie^{i\alpha}$.

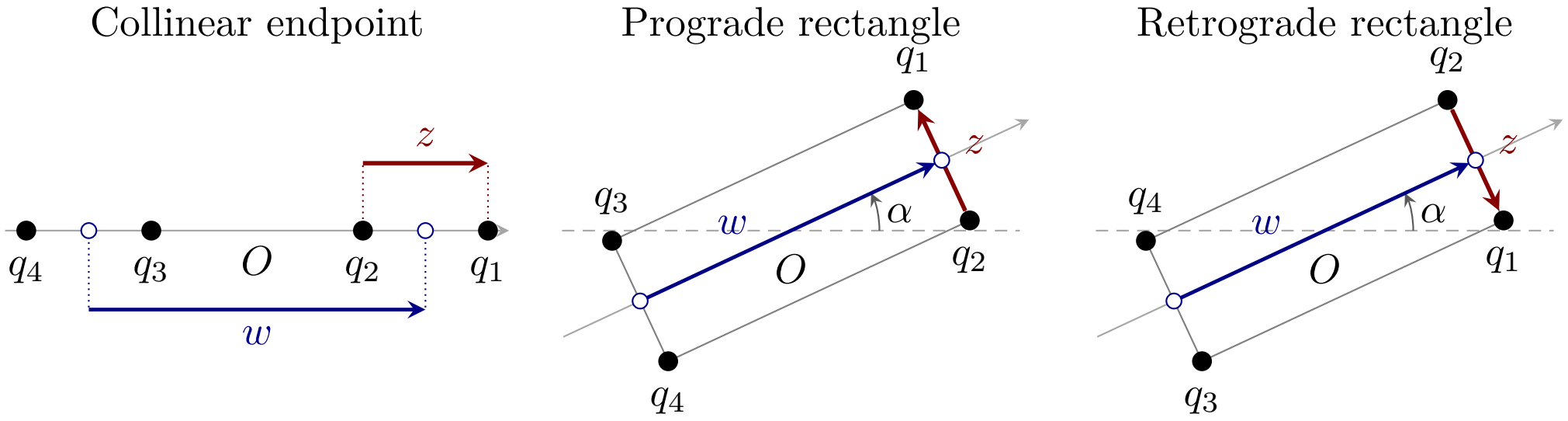
\begin{figure}[htbp]
\centering
\begin{tikzpicture}[x=.82cm,y=.82cm,font=\small,>=stealth,
  star/.style={circle,fill=black,inner sep=1.7pt},
  masscenter/.style={circle,draw=blue!52!black,fill=white,inner sep=1.3pt},
  outside/.style={->,line width=.9pt,blue!52!black},
  inside/.style={->,line width=1.05pt,red!52!black}]
\begin{scope}[shift={(-5.55,0)}]
  \node at (0,2.13) {Collinear endpoint};
  \draw[black!35,->] (-2.62,0)--(2.62,0);
  \draw[blue!39!black,densely dotted] (-1.75,0)--(-1.75,-.82)
                                      (1.75,0)--(1.75,-.82);
  \draw[outside] (-1.75,-.82)--(1.75,-.82) node[midway,below] {$w$};
  \draw[red!45!black,densely dotted] (1.10,0)--(1.10,.70)
                                      (2.40,0)--(2.40,.70);
  \draw[inside] (1.10,.70)--(2.40,.70) node[midway,above] {$z$};
  \foreach \p/\lab in {-2.40/4,-1.10/3,1.10/2,2.40/1}
    \node[star,label={below:$q_{\lab}$}] at (\p,0) {};
  \node[masscenter] at (-1.75,0) {};
  \node[masscenter] at ( 1.75,0) {};
  \node[below] at (0,0) {$O$};
\end{scope}
\begin{scope}[shift={(0,0)}]
  \node at (0,2.13) {Prograde rectangle};
  \draw[black!34,densely dashed] (-2.38,0)--(2.38,0);
  \draw[black!65,->] (.92,0) arc (0:25:.92);
  \node at (1.13,.18) {$\alpha$};
  \begin{scope}[rotate=25]
    \draw[black!35,->] (-2.61,0)--(2.73,0);
    \draw[black!50] (-1.73,-.69) rectangle (1.73,.69);
    \draw[outside] (-1.73,0)--(1.66,0);
    \node[above=2pt,blue!52!black] at (-.67,0) {$w$};
    \draw[inside,shorten <=2.6pt,shorten >=2.6pt] (1.73,-.69)--(1.73,.69);
    \node[anchor=west,red!52!black] at (1.86,.12) {$z$};
    \node[masscenter] at (-1.73,0) {};
    \node[masscenter] at ( 1.73,0) {};
    \node[star,label={above:$q_1$}] at ( 1.73, .69) {};
    \node[star,label={below:$q_2$}] at ( 1.73,-.69) {};
    \node[star,label={above:$q_3$}] at (-1.73, .69) {};
    \node[star,label={below:$q_4$}] at (-1.73,-.69) {};
    \node[below=2pt] at (0,0) {$O$};
  \end{scope}
\end{scope}
\begin{scope}[shift={(5.55,0)}]
  \node at (0,2.13) {Retrograde rectangle};
  \draw[black!34,densely dashed] (-2.38,0)--(2.38,0);
  \draw[black!65,->] (.92,0) arc (0:25:.92);
  \node at (1.13,.18) {$\alpha$};
  \begin{scope}[rotate=25]
    \draw[black!35,->] (-2.61,0)--(2.73,0);
    \draw[black!50] (-1.73,-.69) rectangle (1.73,.69);
    \draw[outside] (-1.73,0)--(1.66,0);
    \node[above=2pt,blue!52!black] at (-.67,0) {$w$};
    \draw[inside,shorten <=2.6pt,shorten >=2.6pt] (1.73,.69)--(1.73,-.69);
    \node[anchor=west,red!52!black] at (1.86,.12) {$z$};
    \node[masscenter] at (-1.73,0) {};
    \node[masscenter] at ( 1.73,0) {};
    \node[star,label={above:$q_2$}] at ( 1.73, .69) {};
    \node[star,label={below:$q_1$}] at ( 1.73,-.69) {};
    \node[star,label={above:$q_4$}] at (-1.73, .69) {};
    \node[star,label={below:$q_3$}] at (-1.73,-.69) {};
    \node[below=2pt] at (0,0) {$O$};
  \end{scope}
\end{scope}
\end{tikzpicture}
\caption{Endpoint configurations of prograde and retrograde
double-double orbits. Filled dots represent bodies and open
dots represent binary centers.}
\label{fig:finite-hand-ends}
\end{figure}

The boundary conditions~\eqref{ends} are equivalent to
those in Kuang and Yan~\cite[Eqs.~(1.1)]{KY}
under the transformation $q\mapsto -q$.
Figure~\ref{fig:finite-hand-ends} also compares the terminal
rectangular configurations of the prograde and retrograde
double-double orbits.
In coordinates aligned with the rectangle axis $e^{i\alpha}$,
bodies $1$ and $2$ have vertical coordinates $b_2$ and $-b_2$
in the prograde configuration, and $-b_2$ and $b_2$ in the
retrograde configuration, respectively.
The initial collinear boundary conditions are the same
in both cases.

The Newtonian action functional on $\Sigma_\alpha$ is
\[
 \mathcal A(q)=\int_0^1\left(\frac12\sum_{i=1}^4|\dot q_i|^2+
                  \sum_{i<j}\frac1{|q_i-q_j|}\right)dt.
\]
For a nonvanishing plane curve $u(t)$, let $\Delta_{[0,1]}\arg u$ denote the net change in a continuous polar angle of $u$ over $[0,1]$.
A number $T>0$ is a period of an extended solution $q(t)$ if $q_j(t+T)=q_j(t)$ for all $j=1,2,3,4$ and all $t\in\mathbb R$. The main result of this paper is as follows.

\begin{theorem}\label{main}
Let $0<\alpha\leq\pi/4$. 
\begin{enumerate}
\renewcommand{\theenumi}{\roman{enumi}}
\renewcommand{\labelenumi}{\textup{(\theenumi)}}
\item\label{main:attainment}
The action $\mathcal A$ attains its minimum on $\Sigma_\alpha$. 
\item\label{main:collision-turn}
Every minimizer is collision-free on $[0,1]$ and satisfies
\[
 \Delta_{[0,1]}\arg w=\alpha,\qquad \Delta_{[0,1]}\arg z=\alpha+\frac\pi2.
\]
\item\label{main:global-extension}
Reflections and rotations extend each minimizer to a global collision-free solution of Newton's equations on $\mathbb R$.
\item\label{main:periodic}
If $\Theta/\pi=2\alpha/\pi=p/d$ with coprime positive integers $p$ and $d$, the extended solution has minimum period $4d$ or $2d$ if the time interval between two collinear
configurations separated by a rotation angle $\Theta$
is normalized to $1$.
\item\label{main:quasiperiodic}
If $\Theta/\pi$ is irrational, the extended solution is quasiperiodic.
\end{enumerate}
\end{theorem}

The paper is organized as follows. In Section~\ref{sec:comparison},
we construct a family of comparison paths, estimate their actions
and establish the existence of action minimizers under the
prescribed boundary conditions.
Section~\ref{sec:collision} gives a decomposition of the action
functional and excludes all possible collisions by comparing
the corresponding action estimates.
In Section~\ref{sec:extension}, we determine the angular
displacements of the minimizing paths and extend them to
periodic or quasiperiodic solutions by using their symmetry
properties.

\section{A comparison path and attainment of the minimum}\label{sec:comparison}
\subsection{An explicit comparison path}\label{sec:test-family}

By symmetry, the kinetic energy $K$ and the potential $U=\sum_{i<j}|q_i-q_j|^{-1}$ simplify to
\begin{align}
 K&=|\dot q_1|^2+|\dot q_2|^2=\tfrac12\bigl(|\dot z|^2+|\dot w|^2\bigr),\notag\\
 U&=\frac{2}{|z|}+\frac{2}{|w|}+\frac{1}{2|q_1|}+\frac{1}{2|q_2|}
   =\frac{2}{|z|}+\frac{2}{|w|}+\frac{1}{|w+z|}+\frac{1}{|w-z|}.\label{KU}
\end{align}
Indeed, the pairs $(1,2)$ and $(3,4)$ have distance $|z|$, the pairs $(1,3)$ and $(2,4)$ have distance $|w|$, and the remaining pairs $(1,4)$ and $(2,3)$ have distances $2|q_1|=|w+z|$ and $2|q_2|=|w-z|$.

We construct a one-parameter family of comparison paths
$q_R\in\Sigma_\alpha$ in which both $w$ and $z$ rotate
at constant angular velocities.
For each $R>0$, set
\begin{equation}\label{test}
 w(t)=Re^{i\alpha t},\qquad
 z(t)=\tfrac{R}{3}e^{i(\alpha+\pi/2)t},\qquad
 q_1(t)=\tfrac12(w+z),\quad q_2(t)=\tfrac12(w-z).
\end{equation}
The endpoints of $q_R$ satisfy~\eqref{ends} with $a_1=a_2=R/3$, $b_1=R/2$ and $b_2=R/6$, and the distances $|w\pm z|\geq 2R/3$ are strictly positive.

Introduce the angle parameters
\[
 N=\frac{\pi}{\alpha}\geq 4,\qquad s=\frac{\alpha+\pi/2}{\alpha}=1+\frac N2 \geq 3.
\]
Along $q_R$, we have $\dot w=i\alpha w$ and
$\dot z=is\alpha z$. Substituting into~\eqref{KU} gives
\[
K=\frac12\alpha^2R^2\left(1+\frac{s^2}{9}\right),
\qquad
U=\frac8R+\frac1{|w+z|}+\frac1{|w-z|}.
\]
Note that
\[
|w+z|^2+|w-z|^2
=2(|w|^2+|z|^2)=\frac{20}{9}R^2
\]
and
\[
|w+z||w-z|=|w^2-z^2|
\geq |w|^2-|z|^2=\frac89R^2.
\]
It follows that
\[
\begin{aligned}
\left(\frac1{|w+z|}+\frac1{|w-z|}\right)^2
&=\frac{|w+z|^2+|w-z|^2}{|w+z|^2|w-z|^2}
+\frac2{|w+z||w-z|}\\
&\leq\frac{45}{16R^2}+\frac9{4R^2}
=\frac{81}{16R^2}.
\end{aligned}
\]
Therefore,
\begin{equation}\label{upperraw}
K=\frac12\alpha^2R^2\left(1+\frac{s^2}{9}\right),
\qquad U\leq\frac{41}{4R}.
\end{equation}

Define
\[
P_\alpha=\frac32\alpha^{2/3},\qquad
\mathcal T(q)=\left(\frac{\mathcal A(q)}{P_\alpha}\right)^{3/2}.
\]

\begin{lemma}\label{lem:comparison-bound}
There exists a comparison path $q_{\rm test}\in\Sigma_\alpha$
such that
\begin{equation}\label{upper}
\mathcal T(q_{\rm test})\leq H(N):=
\frac{41}{4}\sqrt{1+\frac{s^2}{9}}.
\end{equation}
\end{lemma}

\begin{proof}
Integrating~\eqref{upperraw} over $t\in[0,1]$ gives
\[
\mathcal A(q_R)\leq f(R):=\frac12 aR^2+\frac bR,
\qquad
a=\alpha^2(1+s^2/9),\quad b=41/4.
\]
The function $f(R)$ attains its minimum
$\frac32(ab^2)^{1/3}$ at $R_*=(b/a)^{1/3}$.
Taking $q_{\rm test}=q_{R_*}$, we obtain
\[
\begin{aligned}
\mathcal T(q_{\rm test})
\leq
\left(\frac{\frac32(ab^2)^{1/3}}
{\frac32\alpha^{2/3}}\right)^{3/2}
=\frac{b\sqrt a}{\alpha}
=\frac{41}{4}\sqrt{1+\frac{s^2}{9}}.
\end{aligned}
\]
\end{proof}

\subsection{Attainment of the minimum}\label{subsec:attainment}

\begin{proposition}\label{prop:direct-method}
For each $0<\alpha<\pi/2$, the action $\mathcal A$ attains its minimum on $\Sigma_\alpha$.
\end{proposition}

\begin{proof}
Let $a_*=\inf_{q\in\Sigma_\alpha}\mathcal A(q)\le \mathcal A(q_{\rm test})<\infty$ and pick a minimizing sequence $q^{(j)}\in\Sigma_\alpha$ with
\[
 a_*\le\mathcal A(q^{(j)})\le a_*+1/j\le C,
 \qquad C:=\mathcal A(q_{\rm test})+1 .
\]
Write $z_j,w_j$ for the relative coordinates of $q^{(j)}$ and $\|\cdot\|_2$ for the $L^2(0,1)$ norm. Since $U\ge 0$,~\eqref{KU} gives the uniform velocity bound
\[
 \tfrac12\bigl(\|\dot z_j\|_2^2+\|\dot w_j\|_2^2\bigr)\le C.
\]
To bound the initial positions, let $u_j$ be either $w_j$ or $z_j$. Its endpoints are $A=u_j(0)=(r_j,0)$ and $B=u_j(1)=\rho_j(\cos\delta,\sin\delta)$ with $r_j,\rho_j\ge0$, where $\delta=\alpha$ for $w_j$ and $\delta=\alpha+\pi/2$ for $z_j$.
Let $H$ be the orthogonal projection of $A$ onto
the line $\mathbb R(\cos\delta,\sin\delta)$
(see Figure~\ref{fig:direct-projection}). Using the unit normal $n_\delta=(-\sin\delta,\cos\delta)$, we have $n_\delta\cdot B=0$ and
\[
 \begin{aligned}
 r_j\sin\delta
 &= |n_\delta\cdot(B-A)|
 \le |B-A|
 =\left|\int_0^1\dot u_j(t)\,dt\right|\\
 &\le \int_0^1|\dot u_j(t)|\,dt
 \le\|\dot u_j\|_2\le M,\qquad M:=\sqrt{2C}.
 \end{aligned}
\]

\begin{figure}[tbp]
\centering
\begin{tikzpicture}[x=.90cm,y=.90cm,>=Stealth,font=\small,
 projray/.style={black!82,line width=.8pt,->},
 projseg/.style={black!55,line width=.65pt},
 projleg/.style={black,line width=1.0pt}]
\foreach \ang/\xoff/\rlen/\bout/\rr/\paneltext in
 {30/0/3.9/4.7/5.2/{$w_j,\ \delta=\alpha$},120/8.0/3.2/2.25/2.8/{$z_j,\ \delta=\pi/2+\alpha$}} {
 \begin{scope}[xshift=\xoff cm]
 \coordinate (O) at (0,0);
 \coordinate (A) at (\rlen,0);
 \coordinate (B) at (\ang:\bout);
 \coordinate (H) at ($(O)!(A)!(B)$);
 \node at (1.3,3.02) {\paneltext};
 \draw[black!45,->] (-.24,0)--(4.5,0);
 \ifnum\ang>90 \draw[black!70,dashed] (O)--($(O)!1.28!(H)$);\fi
 \draw[projray] (O)--(\ang:\rr);
 \draw[projseg] (A)--(B); \draw[projleg] (A)--(H);
 \begin{scope}[shift={(H)},rotate=\ang]
  \draw[line width=.5pt] (.13,0)--(.13,-.13)--(0,-.13);
 \end{scope}
 \draw[black!65] (.51,0) arc (0:\ang:.51);
 \path (\ang/2:.78) node {$\delta$};
 \fill (O) circle (1.3pt) node[below left] {$O$};
 \fill (A) circle (1.3pt) node[below] {$A$};
 \fill (B) circle (1.3pt) node[left] {$B$};
 \fill (H) circle (1.3pt) node[left] {$H$};
 \end{scope}
}
\end{tikzpicture}
\caption{Orthogonal projection of $A=u_j(0)$ onto the line of the terminal ray. When $\delta>\pi/2$, the foot $H$ lies on the backward extension of the ray; in both cases $AH=r_j\sin\delta\le AB$.}\label{fig:direct-projection}
\end{figure}
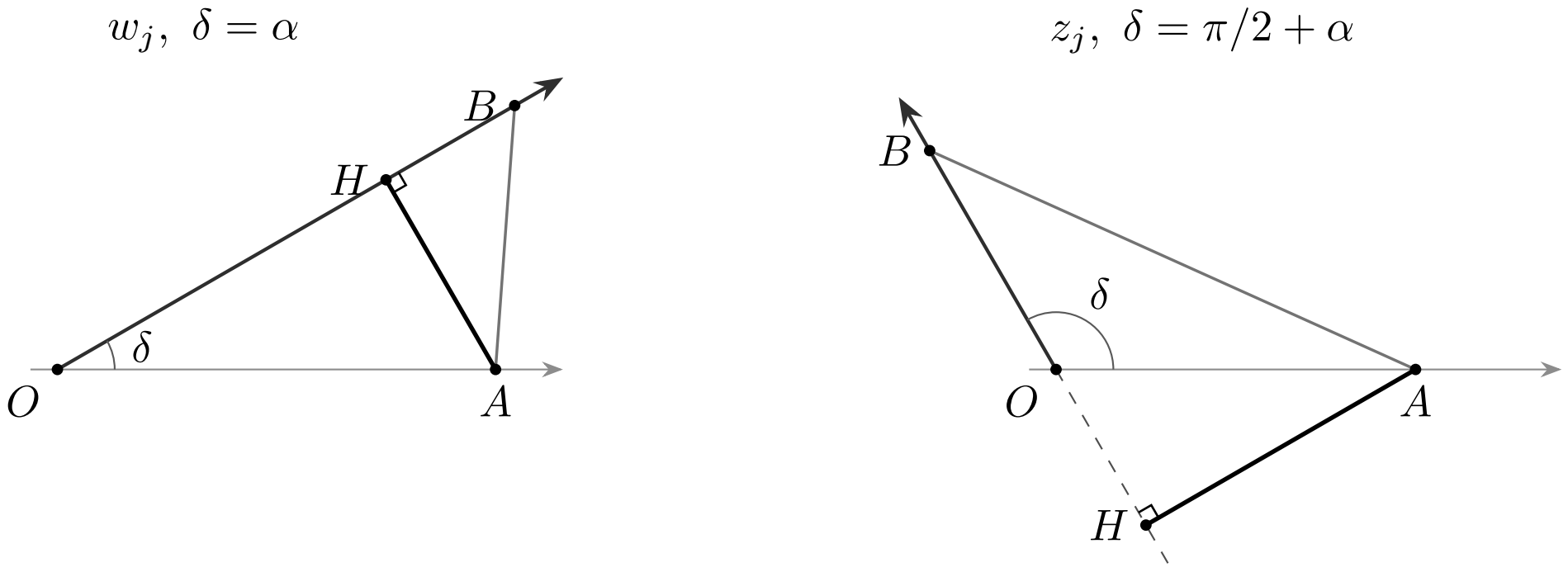
Setting $\delta=\alpha$ and $\delta=\alpha+\pi/2$ gives
\[
 |w_j(0)|\le \frac{M}{\sin\alpha},\qquad |z_j(0)|\le \frac{M}{\cos\alpha}.
\]
For $0\le s\le t\le1$, the Cauchy--Schwarz inequality yields
\[
 |u_j(t)-u_j(s)|\le M\sqrt{t-s},\qquad |u_j(t)|\le |u_j(0)|+M.
\]
Thus $X_j=(z_j,w_j)$ is uniformly bounded and equicontinuous in $C([0,1],\mathbb R^4)$.
By the Arzel\`a--Ascoli theorem and weak compactness in $L^2(0,1;\mathbb R^4)$, we pass to a subsequence along which
\[
 X_j\longrightarrow X=(z,w)\quad\text{uniformly on }[0,1],\qquad
 \dot X_j\rightharpoonup V\quad\text{weakly in }L^2(0,1;\mathbb R^4).
\]
Integrating $\dot X_j$ against $\mathbf 1_{[0,t]}$ in each coordinate shows that $X(t)-X(0)=\int_0^t V(s)\,ds$, so $X\in H^1([0,1],\mathbb R^4)$ with $\dot X=V$ almost everywhere.
Since the endpoint conditions are closed, the
uniform convergence implies that $X$ satisfies
the same boundary conditions as $X_j$.
Consequently, the corresponding path $q_*$
belongs to $\Sigma_\alpha$.

Weak lower semicontinuity of the $L^2$ norm gives $\|\dot X\|_2^2\le\liminf_j\|\dot X_j\|_2^2$, and Fatou's lemma applied to the pointwise limit of $U(q^{(j)}(t))$ gives
\[
 \int_0^1U(q_*)\,dt\le\liminf_{j\to\infty}\int_0^1U(q^{(j)})\,dt.
\]
Adding the kinetic and potential inequalities shows that $\mathcal A(q_*)=a_*$.
\end{proof}

\section{A lower bound for paths with collisions}\label{sec:collision}

In this section, for each $\alpha\in(0,\pi/4]$, we establish
a lower bound on $\mathcal T(q)$ for all
collision paths $q\in\Sigma_\alpha$.

\subsection{Action decomposition and lower bound estimates}
\label{subsec:two-body}

For $0<\delta\leq\pi$ and $T>0$, consider the following
path spaces:
\[
\begin{aligned}
\Gamma_{T,\delta}
&=\{u\in H^1([0,T],\mathbb R^2):
u(0)\cdot u(T)=|u(0)|\,|u(T)|\cos\delta\},\\
\Gamma^*_{T,\delta}
&=\{u\in\Gamma_{T,\delta}:u(t_c)=0
\text{ for some }t_c\in[0,T]\}.
\end{aligned}
\]
For $\mu,k>0$, define the Keplerian action functional
\[
I_{\mu,k,T}:H^1([0,T],\mathbb R^2)
\to\mathbb R\cup\{+\infty\}
\]
by
\[
I_{\mu,k,T}(u)=
\int_0^T\left(\frac{\mu}{2}|\dot u|^2+
\frac{k}{|u|}\right)dt.
\]
The following lemma is from~\cite[Theorem~4.1]{KY}.

\begin{lemma}\label{lem:kepler-action}
Let $\delta\in(0,\pi]$ and $\mu,k,T>0$. Then
\[
\inf_{u\in\Gamma_{T,\delta}}I_{\mu,k,T}(u)
=\frac32(\mu k^2T\delta^2)^{1/3},
\]
and
\[
\inf_{u\in\Gamma^*_{T,\delta}}I_{\mu,k,T}(u)
=\frac32(\mu k^2T\pi^2)^{1/3}.
\]
\end{lemma}

For the paths $u\in H^1([0,T],\mathbb R^2)$ considered below, it follows
from Lemma~\ref{lem:kepler-action} that
\begin{equation}\label{kepler}
I_{\mu,k,T}(u)\geq
\frac32(\mu k^2Td^2)^{1/3},
\end{equation}
where $d\in(0,\pi]$ is the angle between $u(0)$ and
$u(T)$ if $u(t)\neq0$ for all $t\in[0,T]$, and
$d=\pi$ if $u(t_c)=0$ for some $t_c\in[0,T]$.

\begin{figure}[htbp]
\centering
\begin{tikzpicture}[>=Stealth,font=\small,x=0.94cm,y=0.94cm]
\draw[black!50,->] (-.65,0)--(3.75,0) node[right]{$\operatorname{Re}$};
\draw[black!40,->] (0,-2.55)--(0,2.68);
\draw[teal!70!black,densely dashed] (210:.65)--(30:3.18) node[right] {axis, $\alpha=30^\circ$};
\draw[black!40,densely dotted] (80:2.28)--(-20:2.28);
\draw[blue!65!black,thick,->] (0,0)--(80:2.28) node[above right] {$x\;(80^\circ)$};
\draw[orange!75!black,thick,->] (0,0)--(-20:2.28) node[right] {$S_\alpha x\;(-20^\circ)$};
\draw[black!55,dashed,->] (0,0)--(-80:2.28) node[right] {$\bar x\;(-80^\circ)$};
\draw[teal!65!black] (-20:.7) arc (-20:30:.7) (30:.83) arc (30:80:.83);
\node[inner sep=1pt,fill=white] at (9:1.13) {$50^\circ$};
\node at (54:1.21) {$50^\circ$};
\draw[orange!75!black,->] (-80:1.23) arc (-80:-22:1.23);
\node at (-56:1.73) {$60^\circ$};
\fill (0,0) circle (1pt) node[above left]{$O$};
\end{tikzpicture}
\caption{Reflection across the line at angle $\alpha=30^\circ$. Conjugating $x$ and rotating by $2\alpha=60^\circ$
gives the vector $S_\alpha x$.}
\label{fig:mirror-axis}
\end{figure}
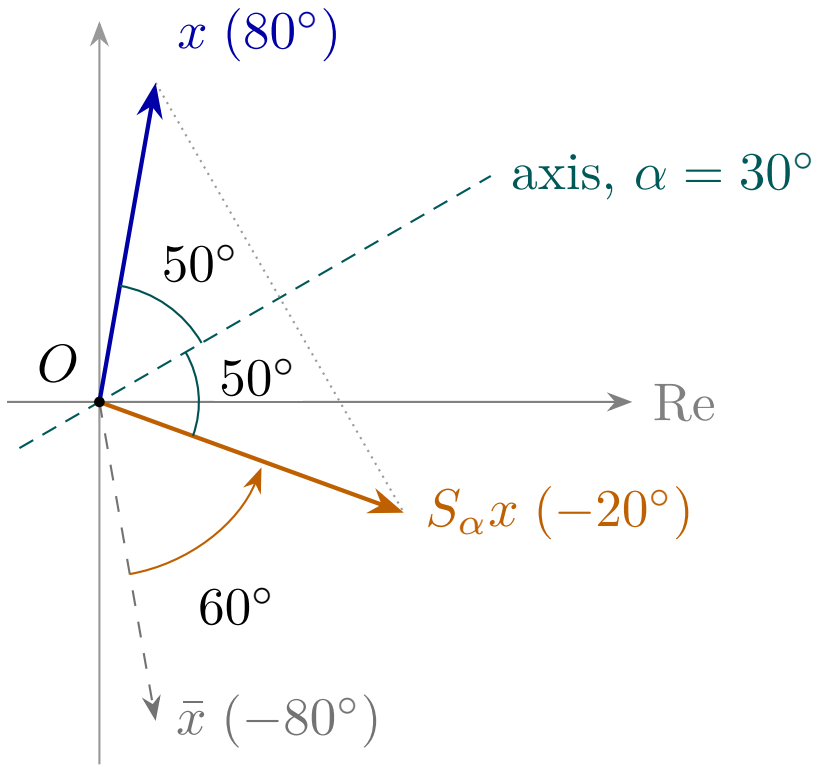

Let $S_\alpha x=e^{2i\alpha}\bar x$ denote reflection across the line $e^{i\alpha}\mathbb R$; it maps a vector of angle $\gamma$ to one of angle $2\alpha-\gamma$ (Figure~\ref{fig:mirror-axis}).
By the boundary conditions~\eqref{ends}, we have
$q_1(1)=S_\alpha q_2(1)$.
Thus we can define a continuous path $\eta$ on $[0,2]$ by
\[
 \eta(t)=
 \begin{cases}
  q_1(t),&0\leq t\leq1,\\
  S_\alpha q_2(2-t),&1\leq t\leq2.
 \end{cases}
\]
By the boundary condition at $t=1$, we have
$\eta\in H^1([0,2],\mathbb R^2)$ for every $q\in\Sigma_\alpha$.
Moreover, by~\eqref{ends},
\[
\eta(0)=q_1(0)=a_1+a_2,\qquad
\eta(2)=S_\alpha q_2(0)=a_1e^{2i\alpha}.
\]
Thus $\eta\in\Gamma_{2,2\alpha}$.

For any $c\in(0,1)$, the kinetic energy in~\eqref{KU}
can be rewritten as
\[
K=\frac{1-c}{2}\bigl(|\dot z|^2+|\dot w|^2\bigr)
+c\bigl(|\dot q_1|^2+|\dot q_2|^2\bigr).
\]
\begin{lemma}\label{lem:action-decomposition}
By the definition of the Keplerian action functional,
the action functional $\mathcal A$ can be
decomposed as follows:
\begin{equation}\label{split}
 \mathcal A(q)=I_{1-c,2,1}(z)+I_{1-c,2,1}(w)
 +I_{2c,1/2,2}(\eta).
\end{equation}
\end{lemma}

\begin{proof}
Since $S_\alpha$ is an orthogonal transformation, by the
definition of $\eta$ and the change of variable $\tau=2-t$,
we have
\[
\begin{aligned}
&\sum_{j=1}^2\int_0^1
\left(c|\dot q_j|^2+\frac{1}{2|q_j|}\right)dt\\
&=\int_0^1\left(c|\dot q_1(t)|^2+\frac{1}{2|q_1(t)|}\right)dt
+\int_1^2\left(c|\dot q_2(2-t)|^2+
\frac{1}{2|q_2(2-t)|}\right)dt\\
&=\int_0^2\left(c|\dot\eta|^2+\frac{1}{2|\eta|}\right)dt.
\end{aligned}
\]
By~\eqref{KU} and the definition of the Keplerian action
functional, we obtain
\begin{equation}
\begin{aligned}
\mathcal A(q)
&=\int_0^1\left[
\frac{1-c}{2}(|\dot z|^2+|\dot w|^2)
+\frac{2}{|z|}+\frac{2}{|w|}
\right]dt\\
&\quad+\int_0^2\left(c|\dot\eta|^2+
\frac{1}{2|\eta|}\right)dt\\
&=I_{1-c,2,1}(z)+I_{1-c,2,1}(w)+I_{2c,1/2,2}(\eta).
\end{aligned}
\end{equation}
\end{proof}

For each curve $u\in\{z,w,\eta\}$, let $d_u$ be the angle used in~\eqref{kepler} and denote $p_u=d_u/\alpha$.
If $u$ has no zeros, the boundary conditions~\eqref{ends}
give the following values of $d_u$ and $p_u$:
\[
\begin{array}{c|ccc}
 u & z & w & \eta\\ \hline
 d_u &\alpha+\pi/2 &\alpha &2\alpha\\
 p_u &s=1+\pi/(2\alpha)&1&2
\end{array}
\]
If $u$ has a zero, then $d_u=\pi$ and $p_u=N=\pi/\alpha$.
Dividing~\eqref{kepler} by $P_\alpha=\frac32\alpha^{2/3}$ gives $I_{\mu,k,T}(u)/P_\alpha\geq (\mu k^2T)^{1/3}p_u^{2/3}$.
By~\eqref{split} and~\eqref{kepler}, we have
\[
\frac{\mathcal A(q)}{P_\alpha}\geq
4^{1/3}(1-c)^{1/3}
\bigl(p_z^{2/3}+p_w^{2/3}\bigr)
+c^{1/3}p_\eta^{2/3}.
\]
Note that for $a,b>0$,
\[
\max_{c\in(0,1)}
\left\{a(1-c)^{1/3}+bc^{1/3}\right\}
=(a^{3/2}+b^{3/2})^{2/3}.
\]
By maximizing the right-hand side over $c\in(0,1)$
and using the definition of $\mathcal T(q)$, we obtain
\begin{equation}\label{bound}
\mathcal T(q)
=\left(\frac{\mathcal A(q)}{P_\alpha}\right)^{3/2}
\geq 2\bigl(p_z^{2/3}+p_w^{2/3}\bigr)^{3/2}+p_\eta.
\end{equation}

\subsection{Exclusion of collisions}\label{subsec:collision-exclusion}

By symmetry, any collision among the four bodies implies that one of $z,w,q_1,q_2$ vanishes: $(1,2)$ or $(3,4)$ collide when $z=0$, $(1,3)$ or $(2,4)$ collide when $w=0$, $(1,4)$ collide when $q_1=0$, and $(2,3)$ collide when $q_2=0$.
The last two cases mean that $\eta$ vanishes on $[0,1]$ or on $[1,2]$.

Write $\Phi(x)=(1+x^{2/3})^{3/2}$.
If $z$ or $w$ has a zero, then $p_u=N$, the other is at least $1$, and $p_\eta\geq2$.
If $\eta$ has a zero, then $p_\eta=N$, $p_z\geq s$, and $p_w\geq1$.
From~\eqref{bound} we get the two collision lower bounds
\begin{equation}\label{collision-cases}
 \begin{array}{c|l}
 \text{path with a zero}&\text{lower bound on }\mathcal T(q)\\ \hline
 z\text{ or }w & 2\Phi(N)+2\\
 \eta & 2\Phi(s)+N .
 \end{array}
\end{equation}
Since $N \ge s \ge 3 > 2$, these lower bounds remain valid when more than one of $z, w, \eta$ has a zero.
\begin{lemma}\label{gap}
For every $N\geq4$, with $s=1+N/2$ and $H(N)$ as in~\eqref{upper},
\[
 H(N)<2N+\tfrac{13}{2}<\min\{2\Phi(N)+2,\,2\Phi(s)+N\}.
\]
\end{lemma}
\begin{proof}
For $x\geq3$, the inequality $x^{2/3}+x^{4/3}\geq 2x$ gives
\[
 \Phi(x)^2=x^2+3(x^{2/3}+x^{4/3})+1\geq x^2+6x+1
          =(x+9/4)^2+\frac{3x}{2}-\frac{65}{16}
          >(x+9/4)^2 ,
\]
because $3x/2-65/16\geq 7/16>0$. Setting $x=N\geq 4$ and $x=s\geq 3$ yields $2\Phi(N)+2>2N+13/2$ and $2\Phi(s)+N>2(1+N/2+9/4)+N=2N+13/2$.

When $N=4$, we have $s=3$ and $H(4)=41\sqrt{2}/4<29/2$ since $41^2=1681<1682=2\cdot29^2$. For $N\geq4$, applying the triangle inequality to the vector sum $(1,s/3)=(1,1)+(0,(N-4)/6)$ gives
\[
 H(N)\leq H(4)+\frac{41}{24}(N-4)
    <\frac{29}{2}+2(N-4)=2N+\frac{13}{2}.
\]
\end{proof}

\begin{proposition}\label{prop:collision-free}
Every minimizer $q_*$ of $\mathcal A$ on $\Sigma_\alpha$
is collision-free on $[0,1]$.
\end{proposition}

\begin{proof}
Suppose that $q_*$ has a collision on $[0,1]$.
Then~\eqref{collision-cases} and Lemma~\ref{gap} give
\[
\mathcal T(q_*)>2N+\frac{13}{2}>H(N)
\geq\mathcal T(q_{\rm test})\geq\mathcal T(q_*),
\]
which is a contradiction.
\end{proof}
Since $q_*$ is collision-free, by the Euler--Lagrange
equations and symmetry, $q_*$ satisfies
Newton's equations in the weak sense.
By standard regularity arguments, $q_*$ is a smooth
solution of Newton's equations on $[0,1]$.

\section{Rotational properties and symmetric extension}
\label{sec:extension}

\subsection{Rotation and reflection of the minimizing paths}
\label{subsec:net-turn}
\label{subsec:reflection}

Let $u$ be either $z$ or $w$ along a minimizer $q_*$.
Since $u$ never vanishes on $[0,1]$ and starts on the positive real axis, we can write $u(t)=r(t)e^{i\phi(t)}$ with $r=|u|>0$ and a continuous angle $\phi\in H^1([0,1],\mathbb R)$ satisfying $\phi(0)=0$.
Differentiating $u=x+iy=re^{i\phi}$ gives
\[
 \bar u\dot u=r\dot r+i r^2\dot\phi,
 \qquad
 \dot\phi
 =\frac{\operatorname{Im}(\bar u\dot u)}{|u|^2}
 =\frac{x\dot y-y\dot x}{x^2+y^2}.
\]
Let $V=\int_0^1|\dot\phi(t)|\,dt$ denote the total
variation of $\phi$ on $[0,1]$. Then
\[
\left|\Delta_{[0,1]}\arg u\right|
=\left|\int_0^1\dot\phi(t)\,dt\right|
\leq V.
\]

\begin{proposition}\label{prop:angular-displacement}
$|\Delta_{[0,1]}\arg u|\leq V<\pi$ for both $u=z$ and $u=w$. By the boundary conditions~\eqref{ends},
\[
\Delta_{[0,1]}\arg w\equiv\alpha\pmod{2\pi},
\qquad
\Delta_{[0,1]}\arg z\equiv\alpha+\frac{\pi}{2}\pmod{2\pi}.
\]
Since $0<\alpha\leq\pi/4$, it follows that
\begin{equation}\label{net}
\Delta_{[0,1]}\arg z=\alpha+\frac{\pi}{2},\qquad
\Delta_{[0,1]}\arg w=\alpha.
\end{equation}
\end{proposition}

\begin{proof}
Suppose that $V\geq\pi$ for
either $u=z$ or $u=w$. Define
\[
\widehat u(t)=r(t)e^{i\widehat\phi(t)},\qquad
\widehat\phi(t)=\frac{\pi}{V}
\int_0^t|\dot\phi(\tau)|\,d\tau.
\]
Since $\widehat\phi(0)=0$ and $\widehat\phi(1)=\pi$,
it follows that $\widehat u\in\Gamma_{1,\pi}$ and $\dot{\widehat\phi}(t)=(\pi/V)|\dot\phi(t)|\leq|\dot\phi(t)|$ almost everywhere.
Comparing the two-body actions of $u$ and $\widehat u$ gives
\[
 I_{\mu,k,1}(u)-I_{\mu,k,1}(\widehat u)
   =\frac{\mu}{2}\left(1-\frac{\pi^2}{V^2}\right)
           \int_0^1r^2\dot\phi^2\,dt\geq0.
\]
Applying~\eqref{kepler} to $\widehat u$ with $d=\pi$ shows that $I_{\mu,k,1}(u)\geq I_{\mu,k,1}(\widehat u)\geq \frac32(\mu k^2\pi^2)^{1/3}$.
Since $p_v\geq 1$ for $v\in\{z,w\}\setminus\{u\}$
and $p_\eta=2$, the same argument as in the
derivation of~\eqref{bound}, together with
Lemma~\ref{gap}, gives
\[
\mathcal T(q_*)\geq 2\Phi(N)+2>H(N)
\geq\mathcal T(q_{\rm test})\geq\mathcal T(q_*),
\]
which is a contradiction.
\end{proof}

\begin{lemma}\label{lem:endpoint-velocities}
The minimizer $q_*$ satisfies
\begin{equation}\label{trans}
\dot z(0^+),\dot w(0^+)\in i\mathbb R,\qquad
\dot w(1^-)=\lambda_w ie^{i\alpha},\qquad
\dot z(1^-)=\lambda_z e^{i\alpha},
\end{equation}
where $\lambda_z,\lambda_w\in\mathbb R$.
\end{lemma}

\begin{proof}
Since $q_*$ is collision-free, the boundary parameters
$a_1,a_2,b_1,b_2$ are strictly positive.
By the Euler--Lagrange equations and integration by parts,
\[
0=\delta\mathcal A(q_*)
=[\dot z\cdot\delta z+\dot w\cdot\delta w]_0^1.
\]
By~\eqref{ends}, the endpoint variations
\[
\delta z(0),\delta w(0)\in\mathbb R,\qquad
\delta w(1)\in e^{i\alpha}\mathbb R,\qquad
\delta z(1)\in ie^{i\alpha}\mathbb R
\]
can be chosen independently. Hence
\[
\begin{aligned}
\dot z(0^+)\cdot 1&=0,\qquad
\dot w(0^+)\cdot 1=0,\\
\dot w(1^-)\cdot e^{i\alpha}&=0,\qquad
\dot z(1^-)\cdot ie^{i\alpha}=0.
\end{aligned}
\]
This yields~\eqref{trans}.
\end{proof}

Let $C x=\bar x$ and $R_\gamma x=e^{i\gamma}x$ act componentwise on $(\mathbb R^2)^4$.
The reflection $S_\alpha=R_{2\alpha}C$ fixes $e^{i\alpha}$ and reverses $ie^{i\alpha}$.
The permutation
\[
 \mathsf P(q_1,q_2,q_3,q_4)=(q_2,q_1,q_4,q_3)
\]
swaps the two bodies within each binary, sends $(z,w)$ to $(-z,w)$, and commutes with $R_\gamma$ and $S_\alpha$.
All these symmetries preserve Newton's equations for equal masses.

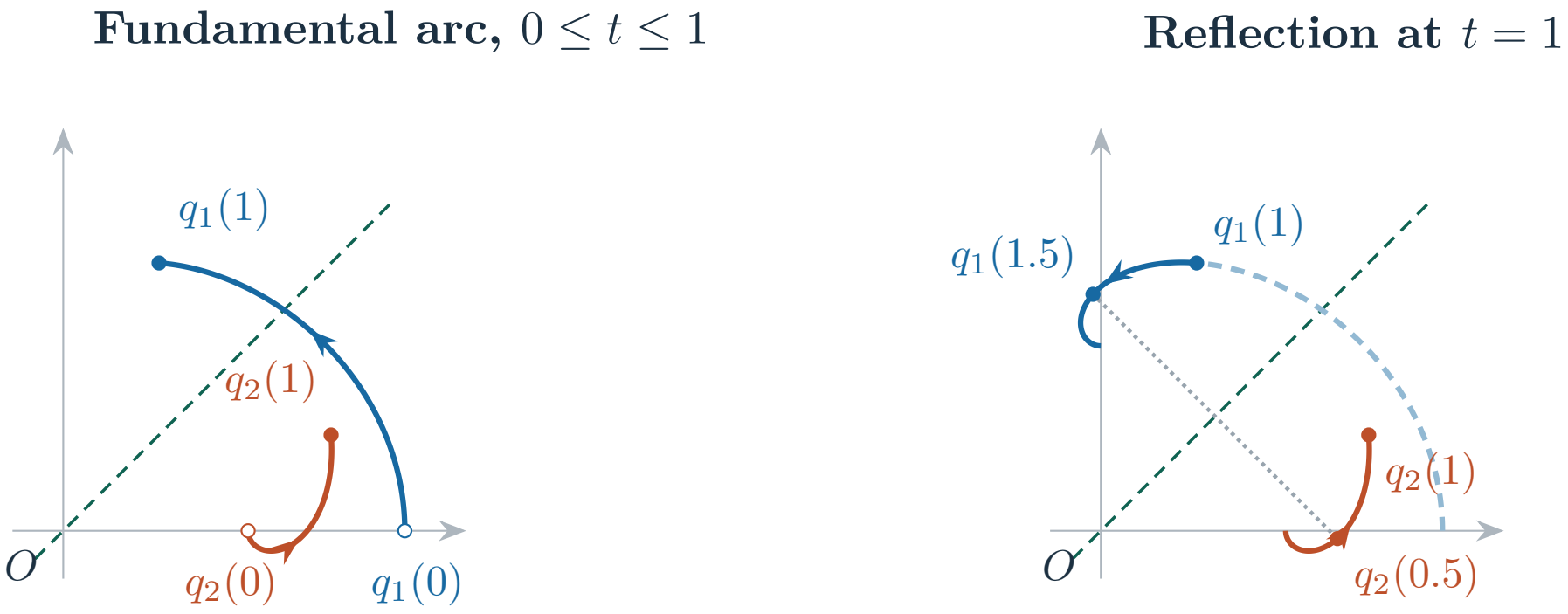
\begin{figure}[htbp]\centering\begingroup
\definecolor{one}{HTML}{1769A2}\definecolor{two}{HTML}{BD4F29}
\definecolor{three}{HTML}{7962A6}\definecolor{four}{HTML}{137C67}
\definecolor{axiscol}{HTML}{98A4AE}\definecolor{ink}{HTML}{1C3041}
\tikzset{ori/.style={axiscol!80,thin},mirror/.style={four!80!black,densely dashed,line width=.65pt},arr/.style={-{Stealth[length=2.1mm,width=1.6mm]}},every node/.style={text=ink,font=\small}}

\begin{tikzpicture}[x=1cm,y=1cm,>=Stealth,scale=.92,transform shape]
\node[font=\normalsize\bfseries] at (3.86000,6.04000) {Fundamental arc, $0\le t\le 1$};
\node[font=\normalsize\bfseries] at (11.70000,6.04000) {Reflection at $t=1$};
\begin{scope}[shift={(1.08,1.93)},x=2.32cm,y=2.32cm]
\draw[ori,arr] (-0.18000,0.00000) -- (1.43000,0.00000);
\draw[ori,arr] (-0.00000,-0.17000) -- (0.00000,1.43000);
\draw[mirror] (-0.10000,-0.10000) -- (1.16000,1.16000);
\node[anchor=north east] at (-0.03000,-0.01200) {$O$};
\draw[one,line width=1.18pt,] plot coordinates {
  (1.21184,0.00000) (1.21169,0.01639) (1.21122,0.03283) (1.21045,0.04919) (1.20936,0.06558) (1.20797,0.08193)
  (1.20628,0.09817) (1.20429,0.11441) (1.20200,0.13052) (1.19941,0.14661) (1.19654,0.16261) (1.19339,0.17847)
  (1.18994,0.19427) (1.18623,0.20997) (1.18226,0.22549) (1.17801,0.24094) (1.17353,0.25621) (1.16877,0.27139)
  (1.16378,0.28643) (1.15857,0.30127) (1.15311,0.31601) (1.14742,0.33059) (1.14154,0.34496) (1.13544,0.35921)
  (1.12915,0.37324) (1.12264,0.38715) (1.11595,0.40089) (1.10910,0.41440) (1.10205,0.42778) (1.09484,0.44098)
  (1.08748,0.45395) (1.07995,0.46678) (1.07229,0.47939) (1.06447,0.49185) (1.05651,0.50412) (1.04844,0.51617)
  (1.04022,0.52807) (1.03188,0.53978) (1.02346,0.55127) (1.01490,0.56261) (1.00626,0.57373) (0.99749,0.58470)
  (0.98863,0.59548) (0.97971,0.60604) (0.97068,0.61645) (0.96156,0.62668) (0.95240,0.63670) (0.94314,0.64656)
  (0.93383,0.65622) (0.92443,0.66572) (0.91497,0.67505) (0.90549,0.68417) (0.89592,0.69314) (0.88630,0.70194)
  (0.87666,0.71054) (0.86695,0.71899) (0.85722,0.72725) (0.84743,0.73536) (0.83760,0.74330) (0.82778,0.75105)
  (0.81789,0.75865) (0.80797,0.76609) (0.79806,0.77335) (0.78810,0.78046) (0.77815,0.78739) (0.76815,0.79418)
  (0.75814,0.80082) (0.74815,0.80727) (0.73811,0.81359) (0.72806,0.81975) (0.71804,0.82574) (0.70799,0.83159)
  (0.69796,0.83727) (0.68791,0.84282) (0.67785,0.84822) (0.66783,0.85345) (0.65778,0.85856) (0.64774,0.86351)
  (0.63774,0.86831) (0.62772,0.87297) (0.61774,0.87748) (0.60775,0.88186) (0.59777,0.88610) (0.58784,0.89018)
  (0.57789,0.89414) (0.56797,0.89796) (0.55810,0.90162) (0.54822,0.90517) (0.53840,0.90856) (0.52857,0.91184)
  (0.51877,0.91498) (0.50903,0.91797) (0.49929,0.92084) (0.48958,0.92359) (0.47993,0.92619) (0.47029,0.92867)
  (0.46072,0.93101) (0.45115,0.93324) (0.44162,0.93534) (0.43216,0.93730) (0.42272,0.93915) (0.41331,0.94087)
  (0.40398,0.94246) (0.39467,0.94394) (0.38543,0.94528) (0.37621,0.94652) (0.36705,0.94763) (0.35796,0.94861)
  (0.34889,0.94948) (0.33988,0.95024)
};
\draw[one,line width=1.15pt,arr] (0.91365,0.67634) -- (0.87601,0.71111);
\filldraw[draw=one,fill=white] (1.21184,0.00000) circle[radius=1.55pt];
\filldraw[draw=one,fill=one] (0.33988,0.95024) circle[radius=1.55pt];
\node[anchor=north,xshift=3pt,text=one] at (1.21184,-0.05500) {$q_1(0)$};
\node[anchor=south west,text=one] at (0.34988,1.00524) {$q_1(1)$};
\draw[two,line width=1.18pt,] plot coordinates {
  (0.65586,0.00000) (0.65596,-0.00363) (0.65626,-0.00725) (0.65676,-0.01085) (0.65745,-0.01443) (0.65834,-0.01797)
  (0.65942,-0.02145) (0.66069,-0.02488) (0.66215,-0.02823) (0.66379,-0.03152) (0.66561,-0.03473) (0.66760,-0.03783)
  (0.66977,-0.04084) (0.67210,-0.04375) (0.67458,-0.04653) (0.67722,-0.04920) (0.68001,-0.05174) (0.68294,-0.05415)
  (0.68601,-0.05642) (0.68920,-0.05854) (0.69252,-0.06053) (0.69596,-0.06236) (0.69950,-0.06403) (0.70316,-0.06555)
  (0.70690,-0.06691) (0.71074,-0.06810) (0.71467,-0.06913) (0.71866,-0.06999) (0.72274,-0.07068) (0.72689,-0.07121)
  (0.73108,-0.07156) (0.73534,-0.07174) (0.73963,-0.07175) (0.74399,-0.07158) (0.74838,-0.07125) (0.75279,-0.07074)
  (0.75724,-0.07006) (0.76171,-0.06921) (0.76618,-0.06819) (0.77069,-0.06700) (0.77518,-0.06564) (0.77970,-0.06411)
  (0.78421,-0.06242) (0.78871,-0.06056) (0.79321,-0.05854) (0.79770,-0.05635) (0.80215,-0.05401) (0.80660,-0.05151)
  (0.81102,-0.04885) (0.81542,-0.04603) (0.81979,-0.04306) (0.82411,-0.03994) (0.82841,-0.03666) (0.83267,-0.03324)
  (0.83688,-0.02968) (0.84105,-0.02596) (0.84517,-0.02211) (0.84925,-0.01811) (0.85327,-0.01397) (0.85723,-0.00970)
  (0.86114,-0.00529) (0.86499,-0.00074) (0.86877,0.00393) (0.87250,0.00874) (0.87616,0.01366) (0.87975,0.01872)
  (0.88328,0.02391) (0.88672,0.02920) (0.89011,0.03463) (0.89342,0.04019) (0.89664,0.04583) (0.89980,0.05162)
  (0.90286,0.05749) (0.90586,0.06350) (0.90877,0.06962) (0.91160,0.07582) (0.91434,0.08215) (0.91700,0.08859)
  (0.91957,0.09510) (0.92205,0.10174) (0.92444,0.10846) (0.92674,0.11530) (0.92895,0.12223) (0.93107,0.12923)
  (0.93309,0.13636) (0.93502,0.14357) (0.93685,0.15084) (0.93858,0.15823) (0.94022,0.16569) (0.94175,0.17325)
  (0.94319,0.18089) (0.94452,0.18859) (0.94576,0.19640) (0.94689,0.20429) (0.94791,0.21223) (0.94883,0.22027)
  (0.94965,0.22835) (0.95035,0.23654) (0.95096,0.24480) (0.95145,0.25310) (0.95183,0.26150) (0.95211,0.26997)
  (0.95227,0.27847) (0.95232,0.28707) (0.95226,0.29570) (0.95208,0.30443) (0.95180,0.31321) (0.95139,0.32202)
  (0.95087,0.33092) (0.95024,0.33988)
};
\draw[two,line width=1.15pt,arr] (0.82040,-0.04263) -- (0.83716,-0.02943);
\filldraw[draw=two,fill=white] (0.65586,0.00000) circle[radius=1.55pt];
\filldraw[draw=two,fill=two] (0.95024,0.33988) circle[radius=1.55pt];
\node[anchor=north,xshift=-4pt,text=two] at (0.65586,-0.05500) {$q_2(0)$};
\node[anchor=south east,text=two] at (0.96024,0.39488) {$q_2(1)$};
\end{scope}
\begin{scope}[shift={(9.62,1.93)},x=2.32cm,y=2.32cm]
\draw[ori,arr] (-0.18000,0.00000) -- (1.43000,0.00000);
\draw[ori,arr] (-0.00000,-0.17000) -- (0.00000,1.43000);
\draw[mirror] (-0.10000,-0.10000) -- (1.16000,1.16000);
\node[anchor=north east] at (-0.03000,-0.01200) {$O$};
\draw[one!47,line width=1.18pt,densely dashed] plot coordinates {
  (1.21184,0.00000) (1.21169,0.01639) (1.21122,0.03283) (1.21045,0.04919) (1.20936,0.06558) (1.20797,0.08193)
  (1.20628,0.09817) (1.20429,0.11441) (1.20200,0.13052) (1.19941,0.14661) (1.19654,0.16261) (1.19339,0.17847)
  (1.18994,0.19427) (1.18623,0.20997) (1.18226,0.22549) (1.17801,0.24094) (1.17353,0.25621) (1.16877,0.27139)
  (1.16378,0.28643) (1.15857,0.30127) (1.15311,0.31601) (1.14742,0.33059) (1.14154,0.34496) (1.13544,0.35921)
  (1.12915,0.37324) (1.12264,0.38715) (1.11595,0.40089) (1.10910,0.41440) (1.10205,0.42778) (1.09484,0.44098)
  (1.08748,0.45395) (1.07995,0.46678) (1.07229,0.47939) (1.06447,0.49185) (1.05651,0.50412) (1.04844,0.51617)
  (1.04022,0.52807) (1.03188,0.53978) (1.02346,0.55127) (1.01490,0.56261) (1.00626,0.57373) (0.99749,0.58470)
  (0.98863,0.59548) (0.97971,0.60604) (0.97068,0.61645) (0.96156,0.62668) (0.95240,0.63670) (0.94314,0.64656)
  (0.93383,0.65622) (0.92443,0.66572) (0.91497,0.67505) (0.90549,0.68417) (0.89592,0.69314) (0.88630,0.70194)
  (0.87666,0.71054) (0.86695,0.71899) (0.85722,0.72725) (0.84743,0.73536) (0.83760,0.74330) (0.82778,0.75105)
  (0.81789,0.75865) (0.80797,0.76609) (0.79806,0.77335) (0.78810,0.78046) (0.77815,0.78739) (0.76815,0.79418)
  (0.75814,0.80082) (0.74815,0.80727) (0.73811,0.81359) (0.72806,0.81975) (0.71804,0.82574) (0.70799,0.83159)
  (0.69796,0.83727) (0.68791,0.84282) (0.67785,0.84822) (0.66783,0.85345) (0.65778,0.85856) (0.64774,0.86351)
  (0.63774,0.86831) (0.62772,0.87297) (0.61774,0.87748) (0.60775,0.88186) (0.59777,0.88610) (0.58784,0.89018)
  (0.57789,0.89414) (0.56797,0.89796) (0.55810,0.90162) (0.54822,0.90517) (0.53840,0.90856) (0.52857,0.91184)
  (0.51877,0.91498) (0.50903,0.91797) (0.49929,0.92084) (0.48958,0.92359) (0.47993,0.92619) (0.47029,0.92867)
  (0.46072,0.93101) (0.45115,0.93324) (0.44162,0.93534) (0.43216,0.93730) (0.42272,0.93915) (0.41331,0.94087)
  (0.40398,0.94246) (0.39467,0.94394) (0.38543,0.94528) (0.37621,0.94652) (0.36705,0.94763) (0.35796,0.94861)
  (0.34889,0.94948) (0.33988,0.95024)
};
\draw[two,line width=1.18pt,] plot coordinates {
  (0.65586,0.00000) (0.65596,-0.00363) (0.65626,-0.00725) (0.65676,-0.01085) (0.65745,-0.01443) (0.65834,-0.01797)
  (0.65942,-0.02145) (0.66069,-0.02488) (0.66215,-0.02823) (0.66379,-0.03152) (0.66561,-0.03473) (0.66760,-0.03783)
  (0.66977,-0.04084) (0.67210,-0.04375) (0.67458,-0.04653) (0.67722,-0.04920) (0.68001,-0.05174) (0.68294,-0.05415)
  (0.68601,-0.05642) (0.68920,-0.05854) (0.69252,-0.06053) (0.69596,-0.06236) (0.69950,-0.06403) (0.70316,-0.06555)
  (0.70690,-0.06691) (0.71074,-0.06810) (0.71467,-0.06913) (0.71866,-0.06999) (0.72274,-0.07068) (0.72689,-0.07121)
  (0.73108,-0.07156) (0.73534,-0.07174) (0.73963,-0.07175) (0.74399,-0.07158) (0.74838,-0.07125) (0.75279,-0.07074)
  (0.75724,-0.07006) (0.76171,-0.06921) (0.76618,-0.06819) (0.77069,-0.06700) (0.77518,-0.06564) (0.77970,-0.06411)
  (0.78421,-0.06242) (0.78871,-0.06056) (0.79321,-0.05854) (0.79770,-0.05635) (0.80215,-0.05401) (0.80660,-0.05151)
  (0.81102,-0.04885) (0.81542,-0.04603) (0.81979,-0.04306) (0.82411,-0.03994) (0.82841,-0.03666) (0.83267,-0.03324)
  (0.83688,-0.02968) (0.84105,-0.02596) (0.84517,-0.02211) (0.84925,-0.01811) (0.85327,-0.01397) (0.85723,-0.00970)
  (0.86114,-0.00529) (0.86499,-0.00074) (0.86877,0.00393) (0.87250,0.00874) (0.87616,0.01366) (0.87975,0.01872)
  (0.88328,0.02391) (0.88672,0.02920) (0.89011,0.03463) (0.89342,0.04019) (0.89664,0.04583) (0.89980,0.05162)
  (0.90286,0.05749) (0.90586,0.06350) (0.90877,0.06962) (0.91160,0.07582) (0.91434,0.08215) (0.91700,0.08859)
  (0.91957,0.09510) (0.92205,0.10174) (0.92444,0.10846) (0.92674,0.11530) (0.92895,0.12223) (0.93107,0.12923)
  (0.93309,0.13636) (0.93502,0.14357) (0.93685,0.15084) (0.93858,0.15823) (0.94022,0.16569) (0.94175,0.17325)
  (0.94319,0.18089) (0.94452,0.18859) (0.94576,0.19640) (0.94689,0.20429) (0.94791,0.21223) (0.94883,0.22027)
  (0.94965,0.22835) (0.95035,0.23654) (0.95096,0.24480) (0.95145,0.25310) (0.95183,0.26150) (0.95211,0.26997)
  (0.95227,0.27847) (0.95232,0.28707) (0.95226,0.29570) (0.95208,0.30443) (0.95180,0.31321) (0.95139,0.32202)
  (0.95087,0.33092) (0.95024,0.33988)
};
\draw[one,line width=1.18pt,] plot coordinates {
  (0.33988,0.95024) (0.33095,0.95087) (0.32205,0.95139) (0.31324,0.95179) (0.30446,0.95208) (0.29573,0.95226)
  (0.28710,0.95232) (0.27850,0.95227) (0.27000,0.95211) (0.26153,0.95183) (0.25313,0.95145) (0.24483,0.95096)
  (0.23657,0.95036) (0.22838,0.94965) (0.22029,0.94883) (0.21225,0.94791) (0.20431,0.94689) (0.19643,0.94576)
  (0.18862,0.94453) (0.18092,0.94319) (0.17327,0.94176) (0.16571,0.94022) (0.15826,0.93859) (0.15087,0.93685)
  (0.14359,0.93503) (0.13638,0.93310) (0.12926,0.93107) (0.12225,0.92896) (0.11532,0.92675) (0.10848,0.92445)
  (0.10177,0.92206) (0.09513,0.91958) (0.08861,0.91701) (0.08217,0.91435) (0.07584,0.91160) (0.06964,0.90878)
  (0.06352,0.90587) (0.05751,0.90287) (0.05164,0.89981) (0.04585,0.89665) (0.04020,0.89343) (0.03465,0.89012)
  (0.02922,0.88674) (0.02393,0.88329) (0.01874,0.87976) (0.01367,0.87617) (0.00875,0.87252) (0.00394,0.86879)
  (-0.00072,0.86501) (-0.00527,0.86115) (-0.00969,0.85724) (-0.01395,0.85328) (-0.01810,0.84926) (-0.02210,0.84518)
  (-0.02595,0.84107) (-0.02966,0.83689) (-0.03323,0.83269) (-0.03665,0.82843) (-0.03993,0.82413) (-0.04305,0.81980)
  (-0.04602,0.81543) (-0.04884,0.81103) (-0.05150,0.80662) (-0.05400,0.80217) (-0.05634,0.79771) (-0.05853,0.79322)
  (-0.06055,0.78872) (-0.06241,0.78423) (-0.06411,0.77971) (-0.06563,0.77520) (-0.06699,0.77070) (-0.06818,0.76620)
  (-0.06920,0.76172) (-0.07006,0.75725) (-0.07074,0.75280) (-0.07124,0.74839) (-0.07158,0.74400) (-0.07175,0.73965)
  (-0.07174,0.73535) (-0.07156,0.73109) (-0.07121,0.72690) (-0.07069,0.72275) (-0.06999,0.71867) (-0.06913,0.71468)
  (-0.06810,0.71075) (-0.06691,0.70691) (-0.06556,0.70317) (-0.06404,0.69951) (-0.06237,0.69598) (-0.06053,0.69253)
  (-0.05855,0.68921) (-0.05643,0.68602) (-0.05416,0.68295) (-0.05174,0.68002) (-0.04921,0.67723) (-0.04654,0.67459)
  (-0.04376,0.67210) (-0.04085,0.66977) (-0.03784,0.66761) (-0.03474,0.66562) (-0.03153,0.66379) (-0.02824,0.66215)
  (-0.02489,0.66070) (-0.02146,0.65942) (-0.01798,0.65834) (-0.01444,0.65745) (-0.01086,0.65676) (-0.00727,0.65626)
  (-0.00364,0.65596) (0.00000,0.65586)
};
\draw[two,line width=1.15pt,arr] (0.87331,0.00981) -- (0.88722,0.02999);
\draw[one,line width=1.15pt,arr] (0.03235,0.88870) -- (0.01197,0.87492);
\filldraw[draw=two,fill=two] (0.95024,0.33988) circle[radius=1.55pt];
\node[anchor=north west,text=two] at (0.95024,0.33988) {$q_2(1)$};
\filldraw[draw=one,fill=one] (0.33988,0.95024) circle[radius=1.55pt];
\node[anchor=south west,text=one] at (0.33988,0.95024) {$q_1(1)$};
\draw[axiscol,densely dotted,line width=.85pt] (0.83898,-0.02783) -- (-0.02783,0.83898);
\filldraw[draw=two,fill=two] (0.83898,-0.02783) circle[radius=1.55pt];
\node[anchor=north west,text=two] at (0.83898,-0.02783) {$q_2(0.5)$};
\filldraw[draw=one,fill=one] (-0.02783,0.83898) circle[radius=1.55pt];
\node[anchor=south east,text=one] at (-0.02783,0.83898) {$q_1(1.5)$};
\end{scope}
\end{tikzpicture}\endgroup
\caption{Extension of the orbit at $t=1$ for $\Theta=\pi/2$.
The blue and orange curves represent the trajectories of
bodies 1 and 2, respectively. In the right figure, the
trajectory of body 1 is smooth at $q_1(1)$, and
$q_1(1.5)$ is obtained by reflecting $q_2(0.5)$
across the line $y=x$.}
\label{fig:join}
\end{figure}

We now extend $q$ from $[0,1]$ to $[1,2]$ by reflecting across the rectangle axis and reversing time:
\begin{equation}\label{rectangle-join}
 q(1+\tau)=\mathsf P S_\alpha q(1-\tau),\qquad 0\le\tau\le1 .
\end{equation}
At $\tau=0$, the boundary relation $q_1(1)=S_\alpha q_2(1)$ implies that the positions match.
For the velocities at $t=1$,~\eqref{trans} gives
\[
 \begin{aligned}
  \dot q_1(1^-)&=\tfrac12(\lambda_w ie^{i\alpha}+\lambda_z e^{i\alpha}),\\
  \dot q_1(1^+)&=-S_\alpha\dot q_2(1^-)
       =-\tfrac12S_\alpha(\lambda_w ie^{i\alpha}-\lambda_z e^{i\alpha})
       =\tfrac12(\lambda_w ie^{i\alpha}+\lambda_z e^{i\alpha}),
 \end{aligned}
\]
and $\dot q_2(1^+)=-S_\alpha\dot q_1(1^-)=(\lambda_w ie^{i\alpha}-\lambda_z e^{i\alpha})/2=\dot q_2(1^-)$.
By symmetry, all four velocities match at $t=1$.
Figures~\ref{fig:join}--\ref{fig:loop} illustrate this continuation for $\Theta=\pi/2$ ($\alpha=\pi/4$), where $S_{\pi/4}(x,y)=(y,x)$ carries $q_2(0.5)$ to $q_1(1.5)$.

\subsection{Global extension of the solution}
\label{subsec:extension-law}

Put $G=R_{2\alpha}\mathsf P=R_\Theta\mathsf P$ and $v_0=\dot q(0^+)$.
At $t=0$, the collinear positions lie on the real axis, so $Cq(0)=q(0)$, while the velocities~\eqref{trans} are vertical, so $Cv_0=-v_0$.
At $t=2$,~\eqref{rectangle-join} gives
\[
 q(2)=\mathsf P S_\alpha q(0)=Gq(0),\qquad
 \dot q(2^-)=-\mathsf P S_\alpha v_0=Gv_0.
\]
We extend $q$ to all of $\mathbb R$ by setting
\[
 q(2j+\tau)=G^j q(\tau),\qquad 0\le\tau\le2,\quad j\in\mathbb Z .
\]
\begin{proposition}\label{prop:global-extension}
By uniqueness for the Newtonian initial value problem, $q(t)$ is a global, smooth, collision-free solution on $\mathbb R$.
\end{proposition}

\begin{figure}[htbp]\centering\begingroup
\definecolor{one}{HTML}{1769A2}\definecolor{two}{HTML}{BD4F29}
\definecolor{three}{HTML}{7962A6}\definecolor{four}{HTML}{137C67}
\definecolor{axiscol}{HTML}{98A4AE}\definecolor{ink}{HTML}{1C3041}
\tikzset{ori/.style={axiscol!80,thin},mirror/.style={four!80!black,densely dashed,line width=.65pt},arr/.style={-{Stealth[length=2.1mm,width=1.6mm]}},every node/.style={text=ink,font=\small}}

\begin{tikzpicture}[x=1cm,y=1cm,>=Stealth,scale=.92,transform shape]
\node[font=\normalsize\bfseries] at (2.70000,5.99000) {$t=0$: collinear};
\begin{scope}[shift={(2.7,3.64)},x=1.46cm,y=1.46cm]
\draw[ori,arr] (-1.53000,0.00000) -- (1.53000,0.00000);
\draw[ori,arr] (-0.00000,-1.36000) -- (0.00000,1.36000);
\filldraw[draw=one,fill=one] (1.21184,0.00000) circle[radius=1.55pt];
\node[anchor=south,text=one] at (1.21184,0.00000) {$q_1$};
\filldraw[draw=two,fill=two] (0.65586,0.00000) circle[radius=1.55pt];
\node[anchor=north,text=two] at (0.65586,0.00000) {$q_2$};
\filldraw[draw=three,fill=three] (-0.65586,0.00000) circle[radius=1.55pt];
\node[anchor=north,text=three] at (-0.65586,0.00000) {$q_3$};
\filldraw[draw=four,fill=four] (-1.21184,0.00000) circle[radius=1.55pt];
\node[anchor=south,text=four] at (-1.21184,0.00000) {$q_4$};
\node[anchor=north east] at (-0.03500,-0.03500) {$O$};
\end{scope}
\node[font=\normalsize\bfseries] at (8.00000,5.99000) {$t=1$: rectangular};
\begin{scope}[shift={(8.0,3.64)},x=1.46cm,y=1.46cm]
\draw[ori,arr] (-1.53000,0.00000) -- (1.53000,0.00000);
\draw[ori,arr] (-0.00000,-1.36000) -- (0.00000,1.36000);
\draw[mirror] (-0.94000,-0.94000) -- (0.94000,0.94000);
\draw[axiscol!90] (0.33988,0.95024) -- (0.95024,0.33988) -- (-0.33988,-0.95024) -- (-0.95024,-0.33988) -- (0.33988,0.95024);
\filldraw[draw=one,fill=one] (0.33988,0.95024) circle[radius=1.55pt];
\node[anchor=south,text=one] at (0.33988,0.95024) {$q_1$};
\filldraw[draw=two,fill=two] (0.95024,0.33988) circle[radius=1.55pt];
\node[anchor=west,text=two] at (0.95024,0.33988) {$q_2$};
\filldraw[draw=three,fill=three] (-0.95024,-0.33988) circle[radius=1.55pt];
\node[anchor=east,text=three] at (-0.95024,-0.33988) {$q_3$};
\filldraw[draw=four,fill=four] (-0.33988,-0.95024) circle[radius=1.55pt];
\node[anchor=north,text=four] at (-0.33988,-0.95024) {$q_4$};
\node[anchor=north east] at (-0.03500,-0.03500) {$O$};
\end{scope}
\node[font=\normalsize\bfseries] at (13.30000,5.99000) {$t=2$: collinear};
\begin{scope}[shift={(13.3,3.64)},x=1.46cm,y=1.46cm]
\draw[ori,arr] (-1.53000,0.00000) -- (1.53000,0.00000);
\draw[ori,arr] (-0.00000,-1.36000) -- (0.00000,1.36000);
\filldraw[draw=one,fill=one] (0.00000,0.65586) circle[radius=1.55pt];
\node[anchor=west,text=one] at (0.00000,0.65586) {$q_1$};
\filldraw[draw=two,fill=two] (0.00000,1.21184) circle[radius=1.55pt];
\node[anchor=west,text=two] at (0.00000,1.21184) {$q_2$};
\filldraw[draw=three,fill=three] (0.00000,-1.21184) circle[radius=1.55pt];
\node[anchor=west,text=three] at (0.00000,-1.21184) {$q_3$};
\filldraw[draw=four,fill=four] (0.00000,-0.65586) circle[radius=1.55pt];
\node[anchor=west,text=four] at (0.00000,-0.65586) {$q_4$};
\node[anchor=north east] at (-0.03500,-0.03500) {$O$};
\end{scope}
\end{tikzpicture}\endgroup
\caption{Configurations at $t=0,1,2$ for $\Theta=\pi/2$.}
\label{fig:three}
\end{figure}
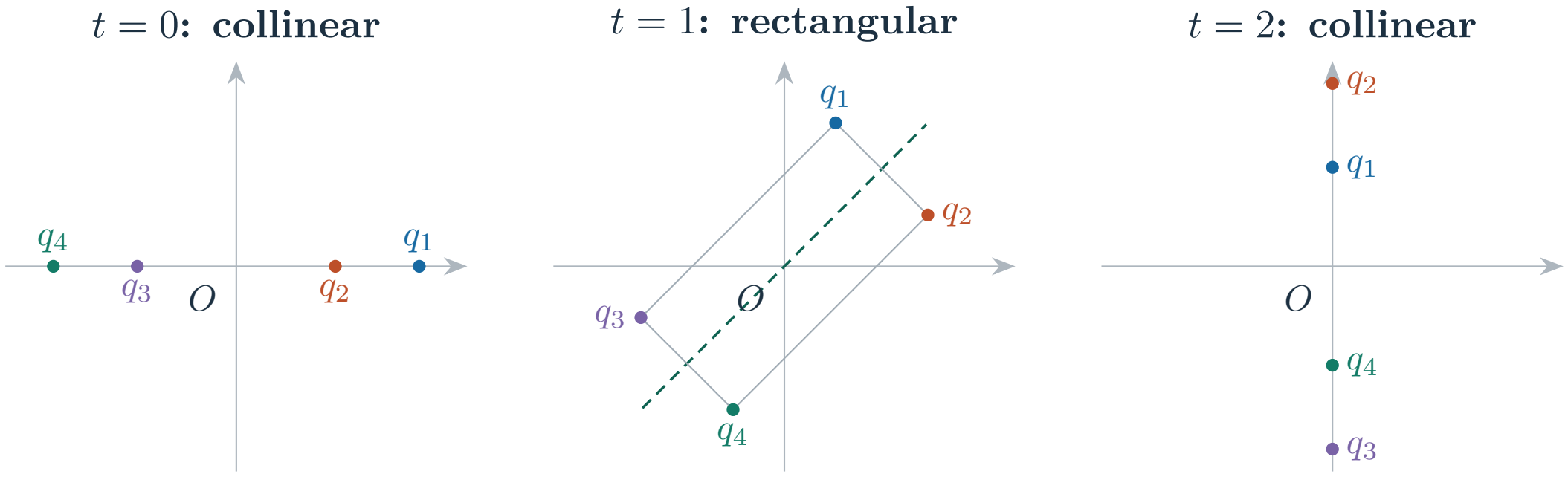

\begin{proof}
Since $q$ and $\dot q$ are continuous at $t=1$ and
$q(2)=Gq(0)$, $\dot q(2^-)=G\dot q(0^+)$,
the extension formula implies that $q$ and $\dot q$
are continuous at $t=2j$ and $t=2j+1$ for all
$j\in\mathbb Z$.
Since $Cq(0)=q(0)$ and $-Cv_0=v_0$, the solutions
$q(t)$ and $Cq(-t)$ have the same initial conditions.
By uniqueness, $q(-t)=Cq(t)$ for all $t\in\mathbb R$.
Since $G^2=R_{2\Theta}$, the extended solution satisfies
\begin{equation}\label{extension-laws}
 q(-t)=Cq(t),\qquad
 q(t+2)=R_\Theta\mathsf P q(t),\qquad
 q(t+4)=R_{2\Theta}q(t).
\end{equation}
\end{proof}
For example, the configurations at $t=0,1,2$ for $\Theta=\pi/2$
($\alpha=\pi/4$) are shown in Figure~\ref{fig:three}.
At $t=0$, $q_1$ and $q_2$ lie on the positive real axis,
with $q_2$ closer to the origin than $q_1$.
At $t=1$, the four bodies form a rectangle symmetric
about the line $y=x$.
At $t=2$, $q_1$ and $q_2$ lie on the positive imaginary
axis, with $q_1$ closer to the origin than $q_2$.

\begin{proposition}\label{prop:positive-periods}
The set of positive periods of the solution $q$ is given by
\begin{equation}\label{period-set}
 \{T>0:q(t+T)=q(t)\ \text{for all }t\in\mathbb R\}
 =\{4h:h\in\mathbb N,\ h\Theta/\pi\in\mathbb Z\}.
\end{equation}
\end{proposition}

\begin{proof}
Let $\psi(t)$ and $\phi(t)$ be the continuous polar angles of $w(t)$ and $z(t)$ on $\mathbb R$ with $\psi(0)=\phi(0)=0$.
On $[0,1]$, ~\eqref{rectangle-join} gives $w(1+\tau)=S_\alpha w(1-\tau)$ and $z(1+\tau)=-S_\alpha z(1-\tau)$.
By~\eqref{net}, $\psi(1)=\alpha$ and
$\phi(1)=\alpha+\pi/2$. From the reflection relations
above and the continuity of $\psi$ and $\phi$, it follows
that for $\chi\in\{\psi,\phi\}$,
\[
 \chi(1+\tau)=2\chi(1)-\chi(1-\tau),
 \qquad 0\leq\tau\leq1.
\]
Taking $\tau=1$ gives
$\psi(2)=2\alpha$ and $\phi(2)=2\alpha+\pi$.
By~\eqref{extension-laws},
\[
 w(t+2)=e^{i\Theta}w(t),\qquad
 z(t+2)=-e^{i\Theta}z(t).
\]
Hence $\psi(t+2)-\psi(t)-2\alpha$ and
$\phi(t+2)-\phi(t)-(2\alpha+\pi)$ are continuous
functions taking values in $2\pi\mathbb Z$.
Therefore, both functions are constant.
Evaluating at $t=0$ gives
\begin{equation}\label{lift-shifts}
 \psi(t+2)-\psi(t)=2\alpha,\qquad
 \phi(t+2)-\phi(t)=2\alpha+\pi
\end{equation}
for all $t\in\mathbb R$.
Consequently, $\psi(t)-\alpha t$ and $\phi(t)-(\alpha+\pi/2)t$ are continuous, $2$-periodic, and bounded on $\mathbb R$.

Now suppose $T>0$ is a period of $q(t)$.
Because $w(t+T)=w(t)$ and $z(t+T)=z(t)$, there are integers $k_w,k_z\in\mathbb Z$ such that $\psi(t+T)-\psi(t)=2\pi k_w$ and $\phi(t+T)-\phi(t)=2\pi k_z$ for all $t\in\mathbb R$.
Since $\psi(0)=\phi(0)=0$, for every positive integer $m$,
\[
 \psi(mT)=2\pi m k_w,\qquad
 \phi(mT)=2\pi m k_z.
\]
By the boundedness of $\psi(t)-\alpha t$ and
$\phi(t)-(\alpha+\pi/2)t$, it follows that
\[
 \lim_{m\to\infty}\frac{\psi(mT)}{mT}=\alpha,\qquad
 \lim_{m\to\infty}\frac{\phi(mT)}{mT}
 =\alpha+\frac{\pi}{2}.
\]
Consequently,
\[
 \alpha T=2\pi k_w,\qquad
 \left(\alpha+\frac{\pi}{2}\right)T=2\pi k_z.
\]
Subtracting the first equation from the second gives
$T=4h$, where $h=k_z-k_w\in\mathbb N$.
Substituting $T=4h$ into the first equation and using
$\Theta=2\alpha$ gives $h\Theta/\pi=k_w\in\mathbb Z$.
Conversely, for every $h\in\mathbb N$ with $h\Theta/\pi\in\mathbb Z$,~\eqref{extension-laws} gives $q(t+4h)=R_{2h\Theta}q(t)=q(t)$.
\end{proof}

\begin{samepage}
\subsection{Proof of Theorem~\ref{main}}\label{subsec:proof-main}

\begin{proof}
\leavevmode
\begin{enumerate}
\renewcommand{\theenumi}{\roman{enumi}}
\renewcommand{\labelenumi}{\textup{(\theenumi)}}
\item Proposition~\ref{prop:direct-method}.
\item Proposition~\ref{prop:collision-free}; Proposition~\ref{prop:angular-displacement}.
\item Proposition~\ref{prop:global-extension}.
\item Proposition~\ref{prop:positive-periods}.
If $\Theta/\pi=p/d$ with $p,d\in\mathbb N$ and
$\gcd(p,d)=1$, then $h\Theta/\pi\in\mathbb Z$
if and only if $h$ is a multiple of $d$.
Therefore, the minimum period of $q$ is $4d$,
or $2d$ in the rescaled time $\sigma=t/2$.
The angular changes of $w$ and $z$ on $[0,4d]$
are $2p\pi$ and $2(p+d)\pi$, respectively.
\item
When $\Theta/\pi$ is irrational, $q$ has no positive
period by~\eqref{period-set}.
Define
\[
 Y(t)=e^{-i\alpha t}q(t).
\]
By~\eqref{extension-laws}, $Y(t+4)=Y(t)$.
Thus $Y(t)$ is $4$-periodic, and $e^{i\alpha t}$
is periodic with period $2\pi/\alpha$.
Since
\( \frac{4}{2\pi/\alpha}
 =\frac{2\alpha}{\pi}
 =\frac{\Theta}{\pi}\notin\mathbb Q,
\)
the solution $q(t)=e^{i\alpha t}Y(t)$ is quasiperiodic.
\end{enumerate}
This completes the proof of Theorem~\ref{main}.
\end{proof}
\end{samepage}

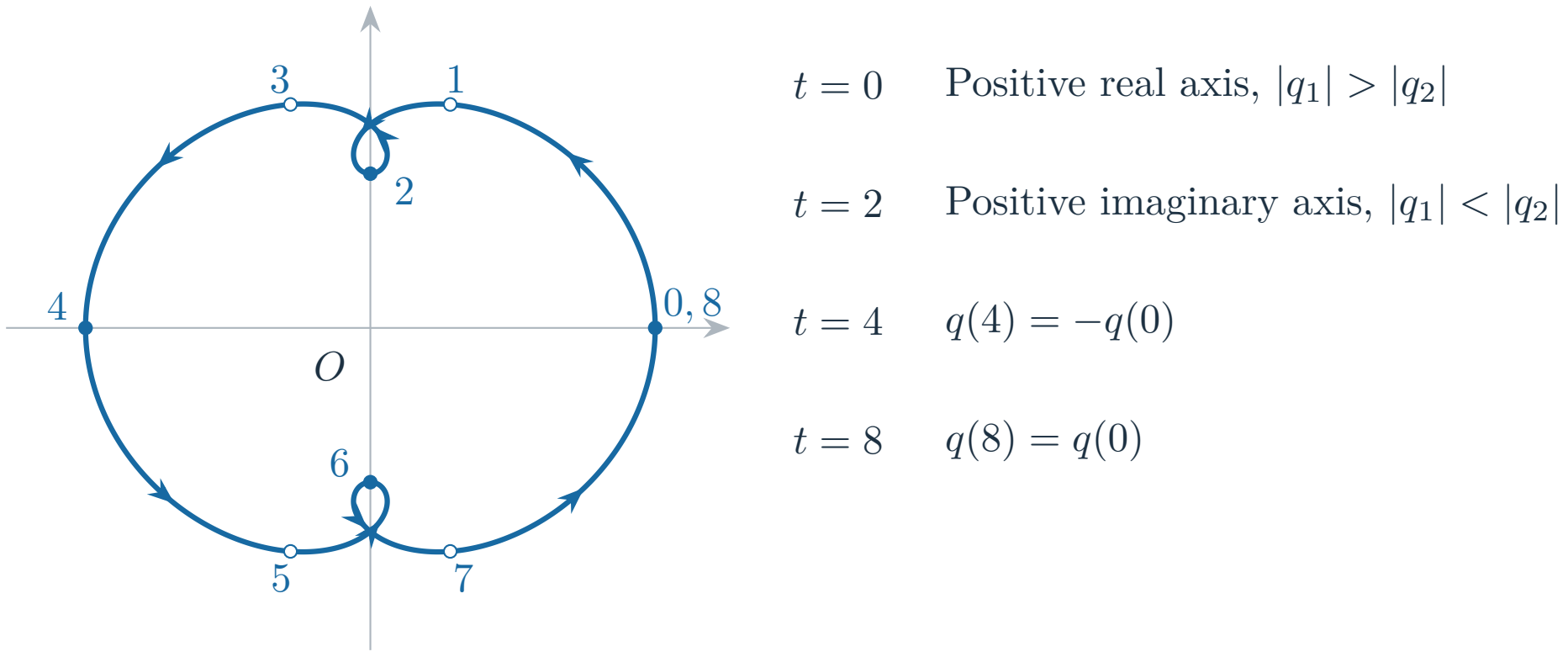
\begin{figure}[htbp]\centering\begingroup
\definecolor{one}{HTML}{1769A2}\definecolor{two}{HTML}{BD4F29}
\definecolor{three}{HTML}{7962A6}\definecolor{four}{HTML}{137C67}
\definecolor{axiscol}{HTML}{98A4AE}\definecolor{ink}{HTML}{1C3041}
\tikzset{ori/.style={axiscol!80,thin},mirror/.style={four!80!black,densely dashed,line width=.65pt},arr/.style={-{Stealth[length=2.1mm,width=1.6mm]}},every node/.style={text=ink,font=\small}}

\begin{tikzpicture}[x=1cm,y=1cm,>=Stealth,scale=.92,transform shape]
\begin{scope}[shift={(4.1,3.41)},x=2.01cm,y=2.01cm]
\draw[ori,arr] (-1.55000,0.00000) -- (1.53000,0.00000);
\draw[ori,arr] (-0.00000,-1.37000) -- (0.00000,1.37000);
\draw[one,line width=1.18pt,] plot coordinates {
  (1.21184,0.00000) (1.21169,0.01639) (1.21122,0.03283) (1.21045,0.04919) (1.20936,0.06558) (1.20797,0.08193)
  (1.20628,0.09817) (1.20429,0.11441) (1.20200,0.13052) (1.19941,0.14661) (1.19654,0.16261) (1.19339,0.17847)
  (1.18994,0.19427) (1.18623,0.20997) (1.18226,0.22549) (1.17801,0.24094) (1.17353,0.25621) (1.16877,0.27139)
  (1.16378,0.28643) (1.15857,0.30127) (1.15311,0.31601) (1.14742,0.33059) (1.14154,0.34496) (1.13544,0.35921)
  (1.12915,0.37324) (1.12264,0.38715) (1.11595,0.40089) (1.10910,0.41440) (1.10205,0.42778) (1.09484,0.44098)
  (1.08748,0.45395) (1.07995,0.46678) (1.07229,0.47939) (1.06447,0.49185) (1.05651,0.50412) (1.04844,0.51617)
  (1.04022,0.52807) (1.03188,0.53978) (1.02346,0.55127) (1.01490,0.56261) (1.00626,0.57373) (0.99749,0.58470)
  (0.98863,0.59548) (0.97971,0.60604) (0.97068,0.61645) (0.96156,0.62668) (0.95240,0.63670) (0.94314,0.64656)
  (0.93383,0.65622) (0.92443,0.66572) (0.91497,0.67505) (0.90549,0.68417) (0.89592,0.69314) (0.88630,0.70194)
  (0.87666,0.71054) (0.86695,0.71899) (0.85722,0.72725) (0.84743,0.73536) (0.83760,0.74330) (0.82778,0.75105)
  (0.81789,0.75865) (0.80797,0.76609) (0.79806,0.77335) (0.78810,0.78046) (0.77815,0.78739) (0.76815,0.79418)
  (0.75814,0.80082) (0.74815,0.80727) (0.73811,0.81359) (0.72806,0.81975) (0.71804,0.82574) (0.70799,0.83159)
  (0.69796,0.83727) (0.68791,0.84282) (0.67785,0.84822) (0.66783,0.85345) (0.65778,0.85856) (0.64774,0.86351)
  (0.63774,0.86831) (0.62772,0.87297) (0.61774,0.87748) (0.60775,0.88186) (0.59777,0.88610) (0.58784,0.89018)
  (0.57789,0.89414) (0.56797,0.89796) (0.55810,0.90162) (0.54822,0.90517) (0.53840,0.90856) (0.52857,0.91184)
  (0.51877,0.91498) (0.50903,0.91797) (0.49929,0.92084) (0.48958,0.92359) (0.47993,0.92619) (0.47029,0.92867)
  (0.46072,0.93101) (0.45115,0.93324) (0.44162,0.93534) (0.43216,0.93730) (0.42272,0.93915) (0.41331,0.94087)
  (0.40398,0.94246) (0.39467,0.94394) (0.38543,0.94528) (0.37621,0.94652) (0.36705,0.94763) (0.35796,0.94861)
  (0.34889,0.94948) (0.33988,0.95024)
};
\draw[one,line width=1.15pt,arr] (0.87179,0.71480) -- (0.83342,0.74662);
\filldraw[draw=one,fill=one] (1.21184,0.00000) circle[radius=1.55pt];
\node[text=one,inner sep=0pt] at (1.37184,0.09000) {$0,8$};
\draw[one,line width=1.18pt,] plot coordinates {
  (0.33988,0.95024) (0.33095,0.95087) (0.32205,0.95139) (0.31324,0.95179) (0.30446,0.95208) (0.29573,0.95226)
  (0.28710,0.95232) (0.27850,0.95227) (0.27000,0.95211) (0.26153,0.95183) (0.25313,0.95145) (0.24483,0.95096)
  (0.23657,0.95036) (0.22838,0.94965) (0.22029,0.94883) (0.21225,0.94791) (0.20431,0.94689) (0.19643,0.94576)
  (0.18862,0.94453) (0.18092,0.94319) (0.17327,0.94176) (0.16571,0.94022) (0.15826,0.93859) (0.15087,0.93685)
  (0.14359,0.93503) (0.13638,0.93310) (0.12926,0.93107) (0.12225,0.92896) (0.11532,0.92675) (0.10848,0.92445)
  (0.10177,0.92206) (0.09513,0.91958) (0.08861,0.91701) (0.08217,0.91435) (0.07584,0.91160) (0.06964,0.90878)
  (0.06352,0.90587) (0.05751,0.90287) (0.05164,0.89981) (0.04585,0.89665) (0.04020,0.89343) (0.03465,0.89012)
  (0.02922,0.88674) (0.02393,0.88329) (0.01874,0.87976) (0.01367,0.87617) (0.00875,0.87252) (0.00394,0.86879)
  (-0.00072,0.86501) (-0.00527,0.86115) (-0.00969,0.85724) (-0.01395,0.85328) (-0.01810,0.84926) (-0.02210,0.84518)
  (-0.02595,0.84107) (-0.02966,0.83689) (-0.03323,0.83269) (-0.03665,0.82843) (-0.03993,0.82413) (-0.04305,0.81980)
  (-0.04602,0.81543) (-0.04884,0.81103) (-0.05150,0.80662) (-0.05400,0.80217) (-0.05634,0.79771) (-0.05853,0.79322)
  (-0.06055,0.78872) (-0.06241,0.78423) (-0.06411,0.77971) (-0.06563,0.77520) (-0.06699,0.77070) (-0.06818,0.76620)
  (-0.06920,0.76172) (-0.07006,0.75725) (-0.07074,0.75280) (-0.07124,0.74839) (-0.07158,0.74400) (-0.07175,0.73965)
  (-0.07174,0.73535) (-0.07156,0.73109) (-0.07121,0.72690) (-0.07069,0.72275) (-0.06999,0.71867) (-0.06913,0.71468)
  (-0.06810,0.71075) (-0.06691,0.70691) (-0.06556,0.70317) (-0.06404,0.69951) (-0.06237,0.69598) (-0.06053,0.69253)
  (-0.05855,0.68921) (-0.05643,0.68602) (-0.05416,0.68295) (-0.05174,0.68002) (-0.04921,0.67723) (-0.04654,0.67459)
  (-0.04376,0.67210) (-0.04085,0.66977) (-0.03784,0.66761) (-0.03474,0.66562) (-0.03153,0.66379) (-0.02824,0.66215)
  (-0.02489,0.66070) (-0.02146,0.65942) (-0.01798,0.65834) (-0.01444,0.65745) (-0.01086,0.65676) (-0.00727,0.65626)
  (-0.00364,0.65596) (0.00000,0.65586)
};
\draw[one,line width=1.15pt,arr] (-0.02783,0.83898) -- (-0.04128,0.82229);
\filldraw[draw=one,fill=white] (0.33988,0.95024) circle[radius=1.55pt];
\node[text=one,inner sep=0pt] at (0.36488,1.05424) {$1$};
\draw[one,line width=1.18pt,] plot coordinates {
  (0.00000,0.65586) (0.00363,0.65596) (0.00725,0.65626) (0.01085,0.65676) (0.01443,0.65745) (0.01797,0.65834)
  (0.02145,0.65942) (0.02488,0.66069) (0.02823,0.66215) (0.03152,0.66379) (0.03473,0.66561) (0.03783,0.66760)
  (0.04084,0.66977) (0.04375,0.67210) (0.04653,0.67458) (0.04920,0.67722) (0.05174,0.68001) (0.05415,0.68294)
  (0.05642,0.68601) (0.05854,0.68920) (0.06053,0.69252) (0.06236,0.69596) (0.06403,0.69950) (0.06555,0.70316)
  (0.06691,0.70690) (0.06810,0.71074) (0.06913,0.71467) (0.06999,0.71866) (0.07068,0.72274) (0.07121,0.72689)
  (0.07156,0.73108) (0.07174,0.73534) (0.07175,0.73963) (0.07158,0.74399) (0.07125,0.74838) (0.07074,0.75279)
  (0.07006,0.75724) (0.06921,0.76171) (0.06819,0.76618) (0.06700,0.77069) (0.06564,0.77518) (0.06411,0.77970)
  (0.06242,0.78421) (0.06056,0.78871) (0.05854,0.79321) (0.05635,0.79770) (0.05401,0.80215) (0.05151,0.80660)
  (0.04885,0.81102) (0.04603,0.81542) (0.04306,0.81979) (0.03994,0.82411) (0.03666,0.82841) (0.03324,0.83267)
  (0.02968,0.83688) (0.02596,0.84105) (0.02211,0.84517) (0.01811,0.84925) (0.01397,0.85327) (0.00970,0.85723)
  (0.00529,0.86114) (0.00074,0.86499) (-0.00393,0.86877) (-0.00874,0.87250) (-0.01366,0.87616) (-0.01872,0.87975)
  (-0.02391,0.88328) (-0.02920,0.88672) (-0.03463,0.89011) (-0.04019,0.89342) (-0.04583,0.89664) (-0.05162,0.89980)
  (-0.05749,0.90286) (-0.06350,0.90586) (-0.06962,0.90877) (-0.07582,0.91160) (-0.08215,0.91434) (-0.08859,0.91700)
  (-0.09510,0.91957) (-0.10174,0.92205) (-0.10846,0.92444) (-0.11530,0.92674) (-0.12223,0.92895) (-0.12923,0.93107)
  (-0.13636,0.93309) (-0.14357,0.93502) (-0.15084,0.93685) (-0.15823,0.93858) (-0.16569,0.94022) (-0.17325,0.94175)
  (-0.18089,0.94319) (-0.18859,0.94452) (-0.19640,0.94576) (-0.20429,0.94689) (-0.21223,0.94791) (-0.22027,0.94883)
  (-0.22835,0.94965) (-0.23654,0.95035) (-0.24480,0.95096) (-0.25310,0.95145) (-0.26150,0.95183) (-0.26997,0.95211)
  (-0.27847,0.95227) (-0.28707,0.95232) (-0.29570,0.95226) (-0.30443,0.95208) (-0.31321,0.95180) (-0.32202,0.95139)
  (-0.33092,0.95087) (-0.33988,0.95024)
};
\draw[one,line width=1.15pt,arr] (0.02783,0.83898) -- (0.01216,0.85497);
\filldraw[draw=one,fill=one] (0.00000,0.65586) circle[radius=1.55pt];
\node[text=one,inner sep=0pt] at (0.14500,0.58086) {$2$};
\draw[one,line width=1.18pt,] plot coordinates {
  (-0.33988,0.95024) (-0.34886,0.94949) (-0.35793,0.94862) (-0.36701,0.94763) (-0.37618,0.94652) (-0.38540,0.94529)
  (-0.39464,0.94394) (-0.40395,0.94247) (-0.41328,0.94088) (-0.42269,0.93915) (-0.43213,0.93731) (-0.44159,0.93534)
  (-0.45112,0.93325) (-0.46069,0.93102) (-0.47026,0.92868) (-0.47990,0.92620) (-0.48954,0.92359) (-0.49925,0.92085)
  (-0.50900,0.91798) (-0.51873,0.91499) (-0.52854,0.91185) (-0.53836,0.90858) (-0.54819,0.90518) (-0.55807,0.90164)
  (-0.56794,0.89797) (-0.57786,0.89415) (-0.58780,0.89019) (-0.59773,0.88611) (-0.60771,0.88187) (-0.61771,0.87750)
  (-0.62769,0.87299) (-0.63771,0.86832) (-0.64771,0.86353) (-0.65775,0.85857) (-0.66780,0.85347) (-0.67782,0.84824)
  (-0.68787,0.84284) (-0.69793,0.83729) (-0.70796,0.83161) (-0.71801,0.82575) (-0.72803,0.81977) (-0.73807,0.81361)
  (-0.74811,0.80729) (-0.75811,0.80084) (-0.76812,0.79421) (-0.77812,0.78741) (-0.78807,0.78048) (-0.79803,0.77337)
  (-0.80794,0.76612) (-0.81786,0.75868) (-0.82774,0.75107) (-0.83757,0.74332) (-0.84740,0.73538) (-0.85719,0.72727)
  (-0.86691,0.71902) (-0.87663,0.71057) (-0.88626,0.70197) (-0.89589,0.69317) (-0.90546,0.68420) (-0.91494,0.67508)
  (-0.92440,0.66575) (-0.93380,0.65625) (-0.94310,0.64660) (-0.95237,0.63673) (-0.96153,0.62672) (-0.97065,0.61649)
  (-0.97968,0.60607) (-0.98860,0.59551) (-0.99746,0.58473) (-1.00623,0.57376) (-1.01487,0.56265) (-1.02343,0.55131)
  (-1.03185,0.53982) (-1.04019,0.52811) (-1.04841,0.51621) (-1.05648,0.50416) (-1.06444,0.49189) (-1.07227,0.47943)
  (-1.07992,0.46682) (-1.08746,0.45399) (-1.09481,0.44102) (-1.10203,0.42783) (-1.10908,0.41445) (-1.11593,0.40093)
  (-1.12262,0.38720) (-1.12913,0.37329) (-1.13541,0.35926) (-1.14152,0.34501) (-1.14740,0.33064) (-1.15309,0.31606)
  (-1.15855,0.30132) (-1.16376,0.28648) (-1.16876,0.27144) (-1.17351,0.25626) (-1.17800,0.24099) (-1.18224,0.22554)
  (-1.18622,0.21002) (-1.18993,0.19433) (-1.19337,0.17852) (-1.19653,0.16267) (-1.19940,0.14666) (-1.20199,0.13057)
  (-1.20428,0.11446) (-1.20628,0.09822) (-1.20797,0.08198) (-1.20936,0.06563) (-1.21045,0.04925) (-1.21122,0.03288)
  (-1.21169,0.01645) (-1.21184,0.00000)
};
\draw[one,line width=1.15pt,arr] (-0.87179,0.71480) -- (-0.90951,0.68033);
\filldraw[draw=one,fill=white] (-0.33988,0.95024) circle[radius=1.55pt];
\node[text=one,inner sep=0pt] at (-0.38488,1.05624) {$3$};
\draw[one,line width=1.18pt,] plot coordinates {
  (-1.21184,0.00000) (-1.21169,-0.01639) (-1.21122,-0.03283) (-1.21045,-0.04919) (-1.20936,-0.06558) (-1.20797,-0.08193)
  (-1.20628,-0.09817) (-1.20429,-0.11441) (-1.20200,-0.13052) (-1.19941,-0.14661) (-1.19654,-0.16261) (-1.19339,-0.17847)
  (-1.18994,-0.19427) (-1.18623,-0.20997) (-1.18226,-0.22549) (-1.17801,-0.24094) (-1.17353,-0.25621) (-1.16877,-0.27139)
  (-1.16378,-0.28643) (-1.15857,-0.30127) (-1.15311,-0.31601) (-1.14742,-0.33059) (-1.14154,-0.34496) (-1.13544,-0.35921)
  (-1.12915,-0.37324) (-1.12264,-0.38715) (-1.11595,-0.40089) (-1.10910,-0.41440) (-1.10205,-0.42778) (-1.09484,-0.44098)
  (-1.08748,-0.45395) (-1.07995,-0.46678) (-1.07229,-0.47939) (-1.06447,-0.49185) (-1.05651,-0.50412) (-1.04844,-0.51617)
  (-1.04022,-0.52807) (-1.03188,-0.53978) (-1.02346,-0.55127) (-1.01490,-0.56261) (-1.00626,-0.57373) (-0.99749,-0.58470)
  (-0.98863,-0.59548) (-0.97971,-0.60604) (-0.97068,-0.61645) (-0.96156,-0.62668) (-0.95240,-0.63670) (-0.94314,-0.64656)
  (-0.93383,-0.65622) (-0.92443,-0.66572) (-0.91497,-0.67505) (-0.90549,-0.68417) (-0.89592,-0.69314) (-0.88630,-0.70194)
  (-0.87666,-0.71054) (-0.86695,-0.71899) (-0.85722,-0.72725) (-0.84743,-0.73536) (-0.83760,-0.74330) (-0.82778,-0.75105)
  (-0.81789,-0.75865) (-0.80797,-0.76609) (-0.79806,-0.77335) (-0.78810,-0.78046) (-0.77815,-0.78739) (-0.76815,-0.79418)
  (-0.75814,-0.80082) (-0.74815,-0.80727) (-0.73811,-0.81359) (-0.72806,-0.81975) (-0.71804,-0.82574) (-0.70799,-0.83159)
  (-0.69796,-0.83727) (-0.68791,-0.84282) (-0.67785,-0.84822) (-0.66783,-0.85345) (-0.65778,-0.85856) (-0.64774,-0.86351)
  (-0.63774,-0.86831) (-0.62772,-0.87297) (-0.61774,-0.87748) (-0.60775,-0.88186) (-0.59777,-0.88610) (-0.58784,-0.89018)
  (-0.57789,-0.89414) (-0.56797,-0.89796) (-0.55810,-0.90162) (-0.54822,-0.90517) (-0.53840,-0.90856) (-0.52857,-0.91184)
  (-0.51877,-0.91498) (-0.50903,-0.91797) (-0.49929,-0.92084) (-0.48958,-0.92359) (-0.47993,-0.92619) (-0.47029,-0.92867)
  (-0.46072,-0.93101) (-0.45115,-0.93324) (-0.44162,-0.93534) (-0.43216,-0.93730) (-0.42272,-0.93915) (-0.41331,-0.94087)
  (-0.40398,-0.94246) (-0.39467,-0.94394) (-0.38543,-0.94528) (-0.37621,-0.94652) (-0.36705,-0.94763) (-0.35796,-0.94861)
  (-0.34889,-0.94948) (-0.33988,-0.95024)
};
\draw[one,line width=1.15pt,arr] (-0.87179,-0.71480) -- (-0.83342,-0.74662);
\filldraw[draw=one,fill=one] (-1.21184,0.00000) circle[radius=1.55pt];
\node[text=one,inner sep=0pt] at (-1.33184,0.09000) {$4$};
\draw[one,line width=1.18pt,] plot coordinates {
  (-0.33988,-0.95024) (-0.33095,-0.95087) (-0.32205,-0.95139) (-0.31324,-0.95179) (-0.30446,-0.95208) (-0.29573,-0.95226)
  (-0.28710,-0.95232) (-0.27850,-0.95227) (-0.27000,-0.95211) (-0.26153,-0.95183) (-0.25313,-0.95145) (-0.24483,-0.95096)
  (-0.23657,-0.95036) (-0.22838,-0.94965) (-0.22029,-0.94883) (-0.21225,-0.94791) (-0.20431,-0.94689) (-0.19643,-0.94576)
  (-0.18862,-0.94453) (-0.18092,-0.94319) (-0.17327,-0.94176) (-0.16571,-0.94022) (-0.15826,-0.93859) (-0.15087,-0.93685)
  (-0.14359,-0.93503) (-0.13638,-0.93310) (-0.12926,-0.93107) (-0.12225,-0.92896) (-0.11532,-0.92675) (-0.10848,-0.92445)
  (-0.10177,-0.92206) (-0.09513,-0.91958) (-0.08861,-0.91701) (-0.08217,-0.91435) (-0.07584,-0.91160) (-0.06964,-0.90878)
  (-0.06352,-0.90587) (-0.05751,-0.90287) (-0.05164,-0.89981) (-0.04585,-0.89665) (-0.04020,-0.89343) (-0.03465,-0.89012)
  (-0.02922,-0.88674) (-0.02393,-0.88329) (-0.01874,-0.87976) (-0.01367,-0.87617) (-0.00875,-0.87252) (-0.00394,-0.86879)
  (0.00072,-0.86501) (0.00527,-0.86115) (0.00969,-0.85724) (0.01395,-0.85328) (0.01810,-0.84926) (0.02210,-0.84518)
  (0.02595,-0.84107) (0.02966,-0.83689) (0.03323,-0.83269) (0.03665,-0.82843) (0.03993,-0.82413) (0.04305,-0.81980)
  (0.04602,-0.81543) (0.04884,-0.81103) (0.05150,-0.80662) (0.05400,-0.80217) (0.05634,-0.79771) (0.05853,-0.79322)
  (0.06055,-0.78872) (0.06241,-0.78423) (0.06411,-0.77971) (0.06563,-0.77520) (0.06699,-0.77070) (0.06818,-0.76620)
  (0.06920,-0.76172) (0.07006,-0.75725) (0.07074,-0.75280) (0.07124,-0.74839) (0.07158,-0.74400) (0.07175,-0.73965)
  (0.07174,-0.73535) (0.07156,-0.73109) (0.07121,-0.72690) (0.07069,-0.72275) (0.06999,-0.71867) (0.06913,-0.71468)
  (0.06810,-0.71075) (0.06691,-0.70691) (0.06556,-0.70317) (0.06404,-0.69951) (0.06237,-0.69598) (0.06053,-0.69253)
  (0.05855,-0.68921) (0.05643,-0.68602) (0.05416,-0.68295) (0.05174,-0.68002) (0.04921,-0.67723) (0.04654,-0.67459)
  (0.04376,-0.67210) (0.04085,-0.66977) (0.03784,-0.66761) (0.03474,-0.66562) (0.03153,-0.66379) (0.02824,-0.66215)
  (0.02489,-0.66070) (0.02146,-0.65942) (0.01798,-0.65834) (0.01444,-0.65745) (0.01086,-0.65676) (0.00727,-0.65626)
  (0.00364,-0.65596) (-0.00000,-0.65586)
};
\draw[one,line width=1.15pt,arr] (0.02783,-0.83898) -- (0.04128,-0.82229);
\filldraw[draw=one,fill=white] (-0.33988,-0.95024) circle[radius=1.55pt];
\node[text=one,inner sep=0pt] at (-0.37988,-1.06524) {$5$};
\draw[one,line width=1.18pt,] plot coordinates {
  (-0.00000,-0.65586) (-0.00363,-0.65596) (-0.00725,-0.65626) (-0.01085,-0.65676) (-0.01443,-0.65745) (-0.01797,-0.65834)
  (-0.02145,-0.65942) (-0.02488,-0.66069) (-0.02823,-0.66215) (-0.03152,-0.66379) (-0.03473,-0.66561) (-0.03783,-0.66760)
  (-0.04084,-0.66977) (-0.04375,-0.67210) (-0.04653,-0.67458) (-0.04920,-0.67722) (-0.05174,-0.68001) (-0.05415,-0.68294)
  (-0.05642,-0.68601) (-0.05854,-0.68920) (-0.06053,-0.69252) (-0.06236,-0.69596) (-0.06403,-0.69950) (-0.06555,-0.70316)
  (-0.06691,-0.70690) (-0.06810,-0.71074) (-0.06913,-0.71467) (-0.06999,-0.71866) (-0.07068,-0.72274) (-0.07121,-0.72689)
  (-0.07156,-0.73108) (-0.07174,-0.73534) (-0.07175,-0.73963) (-0.07158,-0.74399) (-0.07125,-0.74838) (-0.07074,-0.75279)
  (-0.07006,-0.75724) (-0.06921,-0.76171) (-0.06819,-0.76618) (-0.06700,-0.77069) (-0.06564,-0.77518) (-0.06411,-0.77970)
  (-0.06242,-0.78421) (-0.06056,-0.78871) (-0.05854,-0.79321) (-0.05635,-0.79770) (-0.05401,-0.80215) (-0.05151,-0.80660)
  (-0.04885,-0.81102) (-0.04603,-0.81542) (-0.04306,-0.81979) (-0.03994,-0.82411) (-0.03666,-0.82841) (-0.03324,-0.83267)
  (-0.02968,-0.83688) (-0.02596,-0.84105) (-0.02211,-0.84517) (-0.01811,-0.84925) (-0.01397,-0.85327) (-0.00970,-0.85723)
  (-0.00529,-0.86114) (-0.00074,-0.86499) (0.00393,-0.86877) (0.00874,-0.87250) (0.01366,-0.87616) (0.01872,-0.87975)
  (0.02391,-0.88328) (0.02920,-0.88672) (0.03463,-0.89011) (0.04019,-0.89342) (0.04583,-0.89664) (0.05162,-0.89980)
  (0.05749,-0.90286) (0.06350,-0.90586) (0.06962,-0.90877) (0.07582,-0.91160) (0.08215,-0.91434) (0.08859,-0.91700)
  (0.09510,-0.91957) (0.10174,-0.92205) (0.10846,-0.92444) (0.11530,-0.92674) (0.12223,-0.92895) (0.12923,-0.93107)
  (0.13636,-0.93309) (0.14357,-0.93502) (0.15084,-0.93685) (0.15823,-0.93858) (0.16569,-0.94022) (0.17325,-0.94175)
  (0.18089,-0.94319) (0.18859,-0.94452) (0.19640,-0.94576) (0.20429,-0.94689) (0.21223,-0.94791) (0.22027,-0.94883)
  (0.22835,-0.94965) (0.23654,-0.95035) (0.24480,-0.95096) (0.25310,-0.95145) (0.26150,-0.95183) (0.26997,-0.95211)
  (0.27847,-0.95227) (0.28707,-0.95232) (0.29570,-0.95226) (0.30443,-0.95208) (0.31321,-0.95180) (0.32202,-0.95139)
  (0.33092,-0.95087) (0.33988,-0.95024)
};
\draw[one,line width=1.15pt,arr] (-0.02783,-0.83898) -- (-0.01216,-0.85497);
\filldraw[draw=one,fill=one] (-0.00000,-0.65586) circle[radius=1.55pt];
\node[text=one,inner sep=0pt] at (-0.13000,-0.57586) {$6$};
\draw[one,line width=1.18pt,] plot coordinates {
  (0.33988,-0.95024) (0.34886,-0.94949) (0.35793,-0.94862) (0.36701,-0.94763) (0.37618,-0.94652) (0.38540,-0.94529)
  (0.39464,-0.94394) (0.40395,-0.94247) (0.41328,-0.94088) (0.42269,-0.93915) (0.43213,-0.93731) (0.44159,-0.93534)
  (0.45112,-0.93325) (0.46069,-0.93102) (0.47026,-0.92868) (0.47990,-0.92620) (0.48954,-0.92359) (0.49925,-0.92085)
  (0.50900,-0.91798) (0.51873,-0.91499) (0.52854,-0.91185) (0.53836,-0.90858) (0.54819,-0.90518) (0.55807,-0.90164)
  (0.56794,-0.89797) (0.57786,-0.89415) (0.58780,-0.89019) (0.59773,-0.88611) (0.60771,-0.88187) (0.61771,-0.87750)
  (0.62769,-0.87299) (0.63771,-0.86832) (0.64771,-0.86353) (0.65775,-0.85857) (0.66780,-0.85347) (0.67782,-0.84824)
  (0.68787,-0.84284) (0.69793,-0.83729) (0.70796,-0.83161) (0.71801,-0.82575) (0.72803,-0.81977) (0.73807,-0.81361)
  (0.74811,-0.80729) (0.75811,-0.80084) (0.76812,-0.79421) (0.77812,-0.78741) (0.78807,-0.78048) (0.79803,-0.77337)
  (0.80794,-0.76612) (0.81786,-0.75868) (0.82774,-0.75107) (0.83757,-0.74332) (0.84740,-0.73538) (0.85719,-0.72727)
  (0.86691,-0.71902) (0.87663,-0.71057) (0.88626,-0.70197) (0.89589,-0.69317) (0.90546,-0.68420) (0.91494,-0.67508)
  (0.92440,-0.66575) (0.93380,-0.65625) (0.94310,-0.64660) (0.95237,-0.63673) (0.96153,-0.62672) (0.97065,-0.61649)
  (0.97968,-0.60607) (0.98860,-0.59551) (0.99746,-0.58473) (1.00623,-0.57376) (1.01487,-0.56265) (1.02343,-0.55131)
  (1.03185,-0.53982) (1.04019,-0.52811) (1.04841,-0.51621) (1.05648,-0.50416) (1.06444,-0.49189) (1.07227,-0.47943)
  (1.07992,-0.46682) (1.08746,-0.45399) (1.09481,-0.44102) (1.10203,-0.42783) (1.10908,-0.41445) (1.11593,-0.40093)
  (1.12262,-0.38720) (1.12913,-0.37329) (1.13541,-0.35926) (1.14152,-0.34501) (1.14740,-0.33064) (1.15309,-0.31606)
  (1.15855,-0.30132) (1.16376,-0.28648) (1.16876,-0.27144) (1.17351,-0.25626) (1.17800,-0.24099) (1.18224,-0.22554)
  (1.18622,-0.21002) (1.18993,-0.19433) (1.19337,-0.17852) (1.19653,-0.16267) (1.19940,-0.14666) (1.20199,-0.13057)
  (1.20428,-0.11446) (1.20628,-0.09822) (1.20797,-0.08198) (1.20936,-0.06563) (1.21045,-0.04925) (1.21122,-0.03288)
  (1.21169,-0.01645) (1.21184,-0.00000)
};
\draw[one,line width=1.15pt,arr] (0.87179,-0.71480) -- (0.90951,-0.68033);
\filldraw[draw=one,fill=white] (0.33988,-0.95024) circle[radius=1.55pt];
\node[text=one,inner sep=0pt] at (0.39488,-1.06524) {$7$};
\node[anchor=north east] at (-0.03500,-0.03500) {$O$};
\end{scope}
\node[anchor=west] at (7.58000,5.48000) {$t=0$};
\node[anchor=west] at (7.58000,4.47000) {$t=2$};
\node[anchor=west] at (7.58000,3.46000) {$t=4$};
\node[anchor=west] at (7.58000,2.45000) {$t=8$};
\node[anchor=west] at (8.88000,5.48000) {Positive real axis, $|q_1|>|q_2|$};
\node[anchor=west] at (8.88000,4.47000) {Positive imaginary axis, $|q_1|<|q_2|$};
\node[anchor=west] at (8.88000,3.46000) {$q(4)=-q(0)$};
\node[anchor=west] at (8.88000,2.45000) {$q(8)=q(0)$};
\end{tikzpicture}\endgroup
\caption{Trajectory of body $1$ on $[0,8]$ for
$\Theta=\pi/2$. The numbers indicate the values of $t$.
Solid circles represent collinear configurations,
and open circles represent rectangular configurations.}
\label{fig:loop}
\end{figure}

For example, Figure~\ref{fig:loop} shows the trajectory of body $1$
on $[0,8]$ for $\Theta=\pi/2$, where $4d=8$
is the minimum period.

\section*{Acknowledgments}
This manuscript was prepared and revised with the assistance of AI tools, including help with proof analysis, mathematical exposition, reference checking and typesetting. The author takes full responsibility for the content.

\end{document}